\documentclass[12pt]{article}

\usepackage{fontspec, xunicode, xltxtra}  
\usepackage{mathtools}
\usepackage{amsmath,diagbox}
\usepackage{indentfirst}
\usepackage{mathrsfs}
\usepackage{amsfonts}
\usepackage{arydshln}
\usepackage{enumerate}
\usepackage{setspace}
\usepackage{amssymb,amsthm,cases}
\usepackage{amsbsy,pifont}
\usepackage{latexsym,diagbox,tabularx}
\usepackage{amsmath,amscd,bbm,multirow}
\usepackage{graphicx,epsfig,extarrows,dsfont,mathtools}
\usepackage[final,allcolors=blue,colorlinks=true]{hyperref}
\usepackage[normalem]{ulem}
\input xy
\usepackage{caption,subcaption} 
\usepackage{tikz}
\usepackage{tikz-cd}
\usetikzlibrary{decorations.pathreplacing,decorations.markings}
\usetikzlibrary{cd}
\usetikzlibrary{shapes.geometric}
\usetikzlibrary{arrows,arrows.meta}
\usetikzlibrary{graphs,positioning}
\usetikzlibrary{matrix,decorations.pathmorphing}
\usetikzlibrary{math,calc,intersections,through,angles,arrows.meta,shapes.geometric,shadows,quotes,spy,datavisualization,datavisualization.formats.functions,plotmarks}
\tikzset{every picture/.style={samples=300,smooth,line join=round,thick,>=stealth}}
\usepackage{enumerate}
\usepackage{fancyhdr}
\usepackage[sectionbib]{chapterbib}

\tikzset{
	on each segment/.style={
		decorate,
		decoration={
			show path construction,
			moveto code={},
			lineto code={
				\path [#1]
				(\tikzinputsegmentfirst) -- (\tikzinputsegmentlast);
			},
			curveto code={
				\path [#1] (\tikzinputsegmentfirst)
				.. controls
				(\tikzinputsegmentsupporta) and (\tikzinputsegmentsupportb)
				..
				(\tikzinputsegmentlast);
			},
			closepath code={
				\path [#1]
				(\tikzinputsegmentfirst) -- (\tikzinputsegmentlast);
			},
		},
	},
	mid arrow/.style={postaction={decorate,decoration={
				markings,
				mark=at position .5 with {\arrow[#1]{stealth}}
	}}},
}

\numberwithin{equation}{section}

\theoremstyle{plain}
\newtheorem{theorem}{Theorem}[section]

\newtheorem{corollary}[theorem]{Corollary}

\newtheorem{lemma}[theorem]{Lemma}
\newtheorem{proposition}[theorem]{Proposition}

\theoremstyle{definition}

\newtheorem{remark}[theorem]{Remark}

\def\XXint#1#2#3{{\setbox0=\hbox{$#1{#2#3}{\int}$}
		\vcenter{\hbox{$#2#3$}}\kern-.5\wd0}}

\DeclareMathSymbol{\subseteq}{\mathrel}{symbols}{"12}
\DeclareMathSymbol{\supseteq}{\mathrel}{symbols}{"13} 
\DeclareMathSymbol{\subsetneq}{\mathrel}{AMSb}{"28}                  \DeclareMathSymbol{\supsetneq}{\mathrel}{AMSb}{"29}    

\DeclareMathSymbol{\nsubseteq}{\mathrel}{AMSb}{"2A}                  

\DeclareMathSymbol{\nsupseteq}{\mathrel}{AMSb}{"2B}

\DeclareMathDelimiter{\langle}{\mathop}{symbols}{"68}{largesymbols}{"0A}
\DeclareMathDelimiter{\rangle}{\mathclose}{symbols}{"69}{largesymbols}{"0B}

\DeclareSymbolFont{txfontsA}{U}{txmia}{m}{it}
\SetSymbolFont{txfontsA}{bold}{U}{txmia}{bx}{it}
\DeclareFontSubstitution{U}{txmia}{m}{it}
\DeclareMathSymbol{\upalpha}{\mathord}{txfontsA}{"0B}
\DeclareMathSymbol{\upbeta}{\mathord}{txfontsA}{"0C}
\DeclareMathSymbol{\upgamma}{\mathord}{txfontsA}{"0D}
\DeclareMathSymbol{\updelta}{\mathord}{txfontsA}{"0E}
\DeclareMathSymbol{\upepsilon}{\mathord}{txfontsA}{"0F}
\DeclareMathSymbol{\upzeta}{\mathord}{txfontsA}{"10}
\DeclareMathSymbol{\upeta}{\mathord}{txfontsA}{"11}
\DeclareMathSymbol{\uptheta}{\mathord}{txfontsA}{"12}
\DeclareMathSymbol{\upiota}{\mathord}{txfontsA}{"13}
\DeclareMathSymbol{\upkappa}{\mathord}{txfontsA}{"14}
\DeclareMathSymbol{\uplambda}{\mathord}{txfontsA}{"15}
\DeclareMathSymbol{\upmu}{\mathord}{txfontsA}{"16}
\DeclareMathSymbol{\upnu}{\mathord}{txfontsA}{"17}
\DeclareMathSymbol{\upxi}{\mathord}{txfontsA}{"18}
\DeclareMathSymbol{\uppi}{\mathord}{txfontsA}{"19}
\DeclareMathSymbol{\uprho}{\mathord}{txfontsA}{"1A}
\DeclareMathSymbol{\upsigma}{\mathord}{txfontsA}{"1B}
\DeclareMathSymbol{\uptau}{\mathord}{txfontsA}{"1C}
\DeclareMathSymbol{\upupsilon}{\mathord}{txfontsA}{"1D}
\DeclareMathSymbol{\upphi}{\mathord}{txfontsA}{"1E}
\DeclareMathSymbol{\upchi}{\mathord}{txfontsA}{"1F}
\DeclareMathSymbol{\uppsi}{\mathord}{txfontsA}{"20}
\DeclareMathSymbol{\upomega}{\mathord}{txfontsA}{"21}
\DeclareMathSymbol{\upvarepsilon}{\mathord}{txfontsA}{"22}
\DeclareMathSymbol{\upvartheta}{\mathord}{txfontsA}{"23}
\DeclareMathSymbol{\upvarpi}{\mathord}{txfontsA}{"24}
\DeclareMathSymbol{\upvarrho}{\mathord}{txfontsA}{"25}
\DeclareMathSymbol{\upvarsigma}{\mathord}{txfontsA}{"26}
\DeclareMathSymbol{\upvarphi}{\mathord}{txfontsA}{"27}                   

\DeclareSymbolFont{ugmL}{OMX}{mdugm}{m}{n}
\SetSymbolFont{ugmL}{bold}{OMX}{mdugm}{b}{n}
\DeclareMathAccent{\wideparen}{\mathord}{ugmL}{"F3}

\def\pt{\partial}

\def\ra{\rightarrow}

\def\s{\subseteq}

\def\e{\epsilon}

\def\ol{\overline}

\def\vp{\varphi}

\def\llg{\left\langle}

\def\rrg{\right\rangle}

\def\pt{\partial}

\def\Om{\Omega}
\def\la{\lambda}
\def\al{\alpha}

\def\de{\delta}
\def\ga{\gamma}

\def\Ga{\Gamma}
\def\La{\Lambda}

\def\ts{\times}

\def\iy{\infty}

\def\f{\frac}

\def\Span{{\rm{span}}}

\def\df{\mathrm d}

\def\wt{\widetilde}
\def\wh{\widehat}

\def\hra{\hookrightarrow}

\def\diag{{\rm diag}}

\def\mcA{\mathcal{A}}

\def\mcE{\mathcal{E}}
\def\mcD{\mathcal{D}}

	\DeclareMathOperator{\Div}{div}

	\DeclareMathOperator{\dist}{dist}

	\DeclareMathOperator{\supp}{{supp}}

	\newcommand{\R}{\mathbb R}
	\newcommand{\N}{\mathbb N}

\begin{document}

\title{Boundary Observability for a Class of Degenerate Parabolic Equations with Mixed Dirichlet-Neumann Boundary Conditions via Separation of Variables}

\author{ Dong-Hui Yang$^{a}$, Yuanzhi Zhou$^{a}$\footnote{\small
The corresponding author. Email: 262111122@csu.edu.cn}
\\
$^a${\it School of Mathematics and Statistics, Central South University}}

\date{}

\maketitle{}

\begin{abstract}
	In this paper, we investigate the boundary observability of a two-dimensional degenerate parabolic equation in the unit square $\Omega=(0,1)^2$, subject to a mixed Dirichlet-Neumann boundary condition. Specifically, the diffusion matrix is given by $A=\mathrm{diag}(1,x_2^{\alpha})$ with the degeneracy parameter $\alpha\in [1,2)$, where the degeneracy occurs along the Neumann boundary portion $\Gamma_2^0=(0,1)\times\{0\}$. To overcome the analytical difficulties caused by boundary degeneracy and mixed boundary conditions, we first construct appropriate weighted Sobolev spaces and a weighted divergence space, which enable us to establish Green's formulas, characterize the spectrum of the degenerate elliptic operator, and prove the well-posedness of the system. Subsequently, by justifying the method of separation of variables, we reduce the two-dimensional problem to a family of one-dimensional degenerate parabolic equations. Finally, we derive a uniform Carleman estimate for these one-dimensional equations and combine it with Parseval's identity to establish the desired boundary observability inequality, without relying on the classical Lebeau-Robbiano spectral inequality.
	
	\medskip
	
	
	\medskip
	
\end{abstract}

\section{Introduction}

Partial differential equations (PDEs) with mixed Dirichlet-Neumann boundary conditions have been extensively studied, with the primary objective being to establish their well-posedness. While well-posedness is relatively straightforward to obtain for pure Dirichlet or pure Neumann boundary conditions, the mixed Dirichlet-Neumann case presents significantly greater analytical challenges.

The controllability of PDEs is a major branch of mathematical control theory. Uniformly parabolic equations have been widely investigated in the literature \cite{Barcena,Coron,Dautray,Fursikov,Komornik,Lions,Lu,Miller,Privat,Rousseau,Weiss,Yang5,Zuazua}. Over the past three decades, the controllability of degenerate PDEs has also developed rapidly \cite{Alabau,Araruna,Beauchard,Buffe,Cannarsa1,Cannarsa,Guo,Yang,Yang7,Yang8,Yang4,Yang9,Yang2,Yang3,Yang6}. However, studying the controllability of degenerate PDEs is considerably more difficult than in the uniformly parabolic case, primarily due to the breakdown of standard integration-by-parts techniques near the degeneracy. In the one-dimensional setting, this difficulty is largely mitigated because the equations reduce to Sturm-Liouville problems. In contrast, when the spatial dimension is greater than or equal to two, the obstacles associated with integration by parts become pronounced, leaving only a few results available in higher dimensions \cite{Araruna,Cannarsa}. To overcome these challenges, several approaches have been developed, including the approximate coefficients method, shape design, separation of variables, and cut-off techniques \cite{Guo,Yang,Yang7,Yang8,Yang4,Yang9,Yang2,Yang3,Yang6}. Finally, J.-L. Lions' classical Hilbert Uniqueness Method (HUM) \cite{Lions} establishes that controllability is equivalent to an observability inequality for the corresponding adjoint system---a framework that remains valid for degenerate PDEs \cite{Yang1}.

In this paper, we investigate the boundary observability of the following degenerate parabolic equation subject to a mixed Dirichlet-Neumann boundary condition:
\begin{equation}\label{01.27.1}
	\begin{cases}
		\partial_t \varphi - \Div(A\nabla \varphi) = 0, & \text{in } Q, \\
		\varphi = 0, & \text{on } \Sigma - (\Gamma_2^0 \times (0,T)), \\
		\frac{\partial \varphi}{\partial \nu_A} = 0, & \text{on } \Ga_2^0 \times (0,T), \\
		\varphi(0) = \varphi^0, & \text{in } \Omega,
	\end{cases}
\end{equation}
where $\Omega = (0,1)^2$, $Q = \Omega \times (0,T)$ for $T > 0$, and $\Sigma = \partial \Omega \times (0,T)$. Here, the boundary components are defined as
\begin{equation}\label{11.13.1}
	\Gamma_1^i=\{i\}\ts (0,1) \text{ and }  \Ga_2^j=(0,1)\ts \{j\} \text{ for } i,j=0,1,   \text{ with } \La=(0,1) \text{ and } \Ga=\pt\Om - \Ga_2^0,
\end{equation}
and the diffusion matrix $A$ together with the associated elliptic operator $\mcA$ are given by
\begin{equation}\label{11.14.1}
	A = \diag(1, x_2^{\alpha}) \quad \text{and} \quad \mcA \vp=-\Div(A\nabla\vp),
\end{equation}
where $\alpha \in [1,2)$ is a given degeneracy parameter, $\varphi^0 \in L^2(\Omega)$ is the initial datum, and $\frac{\partial \varphi}{\partial \nu_A} = A\nabla \varphi \cdot \nu$ denotes the conormal derivative along $\Sigma$, with $\nu$ being the outward unit normal vector. Notice that the diffusion coefficient $x_2^{\al}$ degenerates along the boundary portion $\Gamma_2^0$.

We remark that interior observability is also of significant interest for system \eqref{01.27.1}; however, that problem has already been addressed in \cite{Yang}. Therefore, the present paper focuses exclusively on the boundary observability problem. Moreover, our approach is inspired by the methods developed in \cite{Araruna,Cannarsa}.

The remainder of this paper is organized as follows. In Section \ref{S2}, we establish the well-posedness of system \eqref{01.27.1}. To this end, we first introduce the appropriate weighted Sobolev spaces in Section \ref{S2.1}. In particular, the weighted divergence space introduced in Section \ref{S2.2} plays a central role in our analysis, enabling us to derive the corresponding Green's formulas in Section \ref{S2.3}. After characterizing the spectrum of the operator $\mcA$ in Section \ref{S2.4}, we prove the existence and uniqueness of weak solutions to the general system \eqref{11.14.8}, of which \eqref{01.27.1} is a special case. In Section \ref{S3}, we investigate the method of separation of variables. Specifically, we first analyze the associated one-dimensional problem in Section \ref{S3.1}---a classical topic studied over the past three decades---and then justify the validity of the separation of variables approach for the two-dimensional system in Section \ref{S3.2}. In Section \ref{S4}, we first derive a uniform Carleman estimate for a family of one-dimensional degenerate parabolic equations, and subsequently combine it with Parseval's identity to obtain the desired boundary observability inequality for system \eqref{01.27.1}. Notably, our proof does not rely on the classical Lebeau-Robbiano spectral inequality.

The main results of this paper are summarized in Lemmas \ref{02.01.L4} and \ref{11.14.L4}, together with Theorems \ref{02.01.T6} and \ref{11.14.T1}.

\section{Preliminaries}\label{S2}

In this section, we establish the well-posedness of system \eqref{11.14.8} (of which system \eqref{01.27.1} is a special case). To this end, we first introduce the appropriate weighted Sobolev spaces and a weighted divergence space, and then derive the corresponding Green's formulas. After characterizing the spectrum of the operator $\mcA$, we finally prove the existence and uniqueness of weak solutions to \eqref{11.14.8}.

\subsection{Weighted Sobolev spaces}\label{S2.1}

We define the space $\wh H^1(\Om;A)$ as follows:
\begin{equation*}
\begin{split}
\wh H^1(\Om;A)=\left\{\vp\in L^2(\Om)\colon \int_\Om A\nabla \vp\cdot\nabla\vp\df x+\int_\Om \vp^2\df x<\infty\right\},
\end{split}
\end{equation*}
equipped with the inner product and norm:
\begin{equation*}
(\vp,\psi)_{\wh H^1(\Om;A)}=\int_\Om \nabla \vp\cdot A\nabla \psi \df x+\int_\Om \vp\psi\df x, \quad 
\|\vp\|_{\wh H^1(\Om;A)}=(\vp,\vp)_{\wh H^1(\Om;A)}^\f{1}{2}.
\end{equation*}
Define
\begin{equation*}
	H^1(\Om;A)=\mbox{the closure of $C^\iy(\ol\Om)$ in } \wh H^1(\Om;A). 
\end{equation*}

Set $\dist(X,Y)=\inf_{x\in X, y\in Y}|x-y|$, and 
\begin{equation*}
	\begin{split} 
	\mcD_\Ga(\ol\Om)
	&=\left\{u\in C^\iy(\ol\Om)\colon 
		\mbox{there exists } \de=\de(u)>0 \mbox{ such that }
		\dist(\supp u, \Ga)>\de \right\},
	\end{split} 
\end{equation*}
where $\Ga$ is defined in \eqref{11.13.1}. Define 
\begin{equation*}
	H_\Ga^1(\Om;A)=\mbox{the closure of $\mcD_\Ga(\ol\Om)$ in } H^1(\Om;A), 
\end{equation*}
and 
\begin{equation*}
	H_\Ga^{-1}(\Om;A)=\mbox{the dual space of } H_\Ga^1(\Om;A) \mbox{ with respect to the pivot space } L^2(\Om). 
\end{equation*}

We introduce the space
\begin{equation*}
H^2(\Om;A)=\left\{\vp\in H_\Ga^1(\Om;A)\colon \int_\Om \left[\Div(A\nabla \vp)\right]^2\df x<\infty\right\},
\end{equation*}
endowed with the inner product:
\begin{equation*}
(\vp, \psi)_{H^2(\Om;A)}=\int_\Om [\Div(A\nabla\vp)][\Div(A\nabla\psi)]\df x+\int_\Om \nabla\vp\cdot A\nabla\psi\df x+\int_\Om \vp\psi\df x,
\end{equation*}
and the norm $\|\vp\|_{H^2(\Om;A)}=(\vp,\vp)_{H^2(\Om;A)}^\f{1}{2}$.

It is straightforward to verify that the spaces 
\begin{equation*}
	H_\Ga^1(\Om;A),\quad  H^1(\Om;A),\quad \wh H^1(\Om;A),\quad H^2(\Om;A)
\end{equation*}
are Hilbert spaces, see \cite{GC,Heinonen}.

\begin{lemma}\label{01.28.L2}
	The space $C^\infty(\overline{\Om})$ is dense in $\widehat{H}^1(\Om;A)$, and consequently $\widehat{H}^1(\Om;A) = H^1(\Om;A)$.
\end{lemma}

\begin{proof}
	Since $C^\infty(\overline{\Om})$ is dense in the classical Sobolev space $H^1(\Om)$ and $H^1(\Om) \hookrightarrow \widehat{H}^1(\Om;A)$ continuously (as $0 < x_2^\alpha < 1$ in $\Omega$), it suffices to show that $H^1(\Om)$ is dense in $\widehat{H}^1(\Om;A)$.
	
	Let $u\in \widehat{H}^1(\Om;A)$. For every $\de\in (0,\frac{1}{4})$, we define the reflected function $u_\delta$ on $\Omega$ by
	\begin{equation*}
		u_\de(x_1,x_2)=
		\begin{cases}
			u(x_1,x_2), & \de < x_2 < 1, \\
			u(x_1, 2\de-x_2), & 0 < x_2 < \de.
		\end{cases}
	\end{equation*}
	Since $u \in H^1((0,1)\times(\delta,1))$ (as $x_2^\alpha \geq \delta^\alpha > 0$ on $(0,1)\times(\delta,1)$) and the reflection across $x_2 = \delta$ preserves continuity of traces, we have $u_\delta \in H^1(\Om)$ for every $\de\in (0,\frac{1}{4})$. 
	
	Notice that for $x_2 \in (0,\delta)$, setting $y_2 = 2\delta - x_2 \in (\delta, 2\delta)$, we have $0 < x_2 < y_2$, and hence $x_2^\alpha \leq y_2^\alpha$. By changing variables $y_2 = 2\delta - x_2$, we obtain
	\begin{equation*}
		\int_{(0,1)\times(0,\delta)} u_\delta^2 \, \df x = \int_{(0,1)\times(\delta,2\delta)} u^2 \, \df x
	\end{equation*}
	and
	\begin{equation*}
		\begin{split}
			\int_{(0,1)\times(0,\delta)} A\nabla u_\delta \cdot \nabla u_\delta \, \df x
			&= \int_0^1 \int_0^\delta \left(\left|\frac{\partial u}{\partial x_1}(x_1, 2\delta-x_2)\right|^2 + x_2^\alpha \left|\frac{\partial u}{\partial x_2}(x_1, 2\delta-x_2)\right|^2\right) \df x_2 \, \df x_1 \\
			&\leq \int_0^1 \int_\delta^{2\delta} \left(\left|\frac{\partial u}{\partial x_1}(x_1, y_2)\right|^2 + y_2^\alpha \left|\frac{\partial u}{\partial x_2}(x_1, y_2)\right|^2\right) \df y_2 \, \df x_1 \\
			&= \int_{(0,1)\times(\delta,2\delta)} A\nabla u \cdot \nabla u \, \df x.
		\end{split}
	\end{equation*}
	Consequently, we estimate
	\begin{equation*}
		\begin{split}
			\|u-u_\de\|_{\widehat{H}^1(\Om;A)}^2
			&=\int_{(0,1)\times(0,\delta)}(u-u_\de)^2\,\df x+\int_{(0,1)\times(0,\delta)} A\nabla(u-u_\de)\cdot \nabla (u-u_\de)\,\df x\\
			&\leq 2\int_{(0,1)\times(0,\delta)} \left(u^2 + u_\delta^2\right)\df x + 2\int_{(0,1)\times(0,\delta)} \left(A\nabla u\cdot \nabla u + A\nabla u_\de\cdot \nabla u_\de\right)\df x\\
			&\leq 2\int_{(0,1)\times(0,2\delta)} u^2\,\df x + 2\int_{(0,1)\times(0,2\delta)} A\nabla u\cdot\nabla u\,\df x.
		\end{split}
	\end{equation*}
	By the absolute continuity of the Lebesgue integral, the right-hand side converges to $0$ as $\de\rightarrow 0^+$. Hence $H^1(\Omega)$ is dense in $\widehat{H}^1(\Omega;A)$, which completes the proof.
\end{proof}

\begin{lemma}\label{01.30.L1}
	The trace operator
	\begin{equation*}
		T: H^1(\Omega;A) \to L^2(\partial\Omega - \Gamma_2^0)
	\end{equation*}
	is well-defined and is a bounded linear operator. Specifically, for any $u \in C^\infty(\overline{\Omega})$, there holds
	\begin{equation*}
		Tu = u \text{ on } \partial\Omega - \Gamma_2^0.
	\end{equation*}
\end{lemma}

\begin{proof}
	We first consider the boundary face $\Gamma_1^0$. For any fixed $\delta \in (0,\frac{1}{4})$, we choose a cutoff function $\zeta=\zeta(x_1) \in C^\infty(\mathbb{R})$ with $0 \leq \zeta \leq 1$ such that 
	\begin{equation*}
		\zeta=1 \mbox{ on } (-\iy, \de), \quad \zeta=0 \mbox{ on } (2\de,+\iy), \quad \mbox{and} \quad |\zeta'|\leq C\de^{-1}, 
	\end{equation*} 
	where $C > 0$ is a generic constant independent of $\delta$ and $u$. Moreover, for any $\e \in (0,\frac{1}{4})$, we select $\xi = \xi(x_2) \in C^\infty(\mathbb{R})$ satisfying
	\begin{equation*}
		0 \leq \xi \leq 1, \quad \xi = 1 \text{ on } [2\e ,1 - 2\e], \quad \xi = 0 \text{ on } (-\iy,\e)\cup (1-\e,+\iy).
	\end{equation*}
	Then, for any $u \in C^\infty(\overline{\Omega})$, applying the fundamental theorem of calculus and Young's inequality, we obtain
	\begin{equation}\label{01.29.1}
		\begin{split}
			\int_{\Gamma_1^0} u^2 \xi \, \mathrm{d}S
			&=\int_{\Gamma_1^0} \zeta(x_1) u^2 \xi \, \mathrm{d}S = -\int_{\Omega} \frac{\partial}{\partial x_1} \left(\zeta(x_1) u^2 \xi\right) \, \mathrm{d}x \\
			&= -\int_{\Omega} u^2 \zeta'(x_1) \xi \, \mathrm{d}x - 2\int_{\Omega} \zeta u \frac{\partial u}{\partial x_1} \xi \, \mathrm{d}x \\
			&\leq C \de^{-1}\int_{(0,2\delta) \times (0,1)} u^2 \, \mathrm{d}x + \delta \int_{(0,2\delta) \times (0,1)} \left|\frac{\partial u}{\partial x_1}\right|^2 \, \mathrm{d}x,
		\end{split}
	\end{equation}
	where we used $0 < \delta < \f{1}{4}$. Letting $\e \to 0^+$ and using the monotone convergence theorem (or dominated convergence theorem), we arrive at
	\begin{equation*}
		\int_{\Gamma_1^0} u^2 \, \mathrm{d}S \leq C\de^{-1} \int_{(0,2\delta) \times (0,1)} u^2 \, \mathrm{d}x + \delta \int_{(0,2\delta) \times (0,1)} \left|\frac{\partial u}{\partial x_1}\right|^2 \, \mathrm{d}x \leq C\de^{-1}\|u\|_{H^1(\Om;A)}^2.
	\end{equation*}
	
	By symmetry, the exact same estimate holds on $\Gamma_1^1$. 
	
	For the top boundary $\Gamma_2^1 = (0,1) \times \{1\}$, we take a cutoff function $\widetilde{\zeta}(x_2) \in C^\infty(\mathbb{R})$ supported in $(1-2\delta, +\infty)$ with $\widetilde{\zeta} = 1$ on $(1-\delta, +\infty)$ and $|\widetilde{\zeta}'| \leq C\delta^{-1}$. Since $x_2^\alpha \geq (1-2\delta)^\alpha > 0$ on $(0,1) \times (1-2\delta, 1)$, integrating along the $x_2$-direction yields
	\begin{equation*}
		\begin{split} 
		\int_{\Gamma_2^1} u^2 \, \mathrm{d}S &\leq C\de^{-1} \int_{(0,1) \times (1-2\delta, 1)} u^2 \, \mathrm{d}x + \frac{\delta}{(1-2\delta)^\alpha} \int_{(0,1) \times (1-2\delta, 1)} x_2^\alpha \left|\frac{\partial u}{\partial x_2}\right|^2 \, \mathrm{d}x\\ 
		&\leq C(\delta, \alpha)\|u\|_{H^1(\Om;A)}^2.
		\end{split} 
	\end{equation*}
	
	Fixing $\delta = \frac{1}{8}$, we combine the estimates on $\Gamma_1^0$, $\Gamma_1^1$, and $\Gamma_2^1$ to get
	\begin{equation*}
		\|u\|_{L^2(\partial\Omega - \Gamma_2^0)} \leq C(\alpha)\|u\|_{H^1(\Omega;A)}, \mbox{ for all } u \in C^\infty(\overline{\Omega}).
	\end{equation*}
	
	Since $C^\infty(\overline{\Omega})$ is dense in $H^1(\Omega;A)$, the trace operator $T: H^1(\Omega;A) \to L^2(\partial\Omega - \Gamma_2^0)$ uniquely extends to a bounded linear operator satisfying $Tu = u$ on $\partial\Omega - \Gamma_2^0$ for all $u \in C^\infty(\overline{\Omega})$. This completes the proof.
\end{proof}

\begin{remark}
	In Lemma \ref{01.30.L1}, we have defined the trace operator on $\partial\Omega - \Gamma_2^0$, where the diffusion matrix $A$ remains uniformly elliptic. This definition aligns with the classical trace theorem (see, e.g., \cite[Theorem 1, p.~258]{Evans}). In contrast, due to the strong degeneracy parameter $\alpha \in [1,2)$, functions in $H^1(\Omega;A)$ do not admit a classical trace on the degenerate boundary $\Gamma_2^0$ in general. Instead, for smoother functions in $H^2(\Omega;A)$, the boundary behavior on $\Gamma_2^0$ is characterized through the weighted conormal derivative $\frac{\partial \varphi}{\partial \nu_A}$, which will be made precise in the subsequent analysis.
\end{remark}

Next, we aim to establish a characterization analogous to \cite[Theorem 2, p.~259]{Evans}.

\begin{lemma}\label{01.29.L1}
	\begin{equation*}
		H_\Ga^1(\Om;A)=\left\{u\in H^1(\Om;A)\colon Tu=0 \text{ \rm on } \pt\Om - \Ga_2^0\right\}.
	\end{equation*}
\end{lemma}

\begin{proof}
	It is evident from Lemma \ref{01.30.L1} and the definition of $H_\Ga^1(\Om;A)$ that
	\begin{equation*}
		H_\Ga^1(\Om;A)\s \left\{u\in H^1(\Om;A)\colon Tu=0 \text{ \rm on } \pt\Om - \Ga_2^0\right\}.
	\end{equation*}
	
	Conversely, let $u \in H^1(\Om;A)$ satisfy $Tu=0$ on $\pt\Om - \Ga_2^0$. 
	
	First, we localize $u$ away from $\Ga_1^0$. By the definition of $H^1(\Om;A)$, there exists a sequence $\{u_k\}\s C^\iy(\ol\Om)$ such that $u_k\ra u$ strongly in $H^1(\Om;A)$, and hence $u_k\ra Tu=0$ in $L^2(\Ga_1^0)$ as $k\to\infty$ by Lemma \ref{01.30.L1}. For any $x_1\in (0,1)$ and $x_2\in \La$, we have
	\begin{equation*} 
		|u_k(x_1,x_2)|\leq |u_k(0, x_2)|+\int_0^{x_1} \left|\f{\pt u_k}{\pt x_1}(s,x_2)\right|\df s.
	\end{equation*}
	Squaring both sides, applying H\"older's inequality, and integrating over $x_2\in \La=(0,1)$, we get
	\begin{equation*}
		\int_{\La}|u_k(x_1,x_2)|^2\df x_2\leq 2\int_{\La}|u_k(0,x_2)|^2\df x_2+2x_1\int_0^{x_1}\int_{\La}\left|\f{\pt u_k}{\pt x_1}(s,x_2)\right|^2\df x_2\df s.
	\end{equation*}
	Letting $k\ra \iy$ and using $u_k(0,\cdot)\ra 0$ in $L^2(\La)$, we deduce that for almost every $x_1\in (0,1)$,
	\begin{equation}\label{01.29.2}
		\int_{\La}|u(x_1,x_2)|^2\df x_2\leq 2x_1\int_0^{x_1}\int_{\La}\left|\f{\pt u}{\pt x_1}(s,x_2)\right|^2\df x_2\df s.
	\end{equation}
	
	Now, choose a cutoff function $\zeta=\zeta(r)\in C^\iy(\R)$ satisfying
	\begin{equation*}
		0\leq \zeta\leq 1,\quad \zeta=1 \text{ on } (-\iy,1), \quad \zeta=0 \text{ on } (2,+\iy),
	\end{equation*}
	and for each integer $n \geq 4$, define
	\begin{equation*}
		\zeta_n(x_1)=\zeta(nx_1), \quad u_{1,n}(x)=u(x)(1-\zeta_n(x_1)).
	\end{equation*}
	Since $\frac{\partial u_{1,n}}{\partial x_1}=\frac{\partial u}{\partial x_1}(1-\zeta_n)-n u\zeta'(nx_1)$ and $\frac{\partial u_{1,n}}{\partial x_2}=\frac{\partial u}{\partial x_2}(1-\zeta_n)$, it follows from \eqref{01.29.2} that
	\begin{equation*}
		\begin{split}
			\int_{\Om}A\nabla (u_{1,n}-u)\cdot \nabla (u_{1,n}-u)\df x
			&\leq C\int_\Om \zeta_n^2A\nabla u\cdot \nabla u\df x+C n^2\int_0^\f{2}{n}\int_{\La}u^2\df x_2\df x_1\\
			&\leq C\int_\Om \zeta_n^2A\nabla u\cdot \nabla u\df x+C \int_0^\f{2}{n}\int_{\La}\left|\f{\pt u}{\pt x_1}\right|^2\df x_2\df s\ra 0  
		\end{split}
	\end{equation*}
	as $n\ra\iy$, by the dominated convergence theorem. Together with $u_{1,n}\ra u$ in $L^2(\Om)$, this implies $u_{1,n}\ra u$ strongly in $H^1(\Om;A)$, with $\supp u_{1,n}\s [\f{1}{n},1]\ts [0,1]$.
	
	By a symmetric argument near $\Ga_1^1$, and by applying the same cutoff procedure near the top boundary $\Ga_2^1$ (noting that $x_2^\alpha \geq (1-\frac{2}{n})^\alpha \geq 2^{-\alpha} > 0$ on $(0,1)\times(1-\frac{2}{n},1)$ for $n\geq 4$), we obtain a sequence $\{v_n\}\s H^1(\Om;A)$ such that $v_n\ra u$ strongly in $H^1(\Om;A)$ and
	\begin{equation*}
		\supp v_n \s \left[\f{1}{n}, 1-\f{1}{n}\right]\ts \left[0, 1-\f{1}{n}\right].
	\end{equation*}
	
	Finally, for each fixed $n\geq 4$, choose a smooth cutoff function $\eta_n \in \mcD_\Ga(\ol\Om)$ such that $\eta_n = 1$ on $[\f{1}{n}, 1-\f{1}{n}]\ts [0, 1-\f{1}{n}]$ and $\supp \eta_n \s [\f{1}{2n}, 1-\f{1}{2n}]\ts [0, 1-\f{1}{2n}]$. Taking a sequence $\{h_k\}\s C^\iy(\ol\Om)$ converging to $v_n$ in $H^1(\Om;A)$, we have $\eta_n h_k \in \mcD_\Ga(\ol\Om)$ and $\eta_n h_k \ra \eta_n v_n = v_n$ strongly in $H^1(\Om;A)$ as $k\ra\iy$. Hence $v_n\in H_\Ga^1(\Om;A)$ for all $n\geq 4$, which implies $u\in H_\Ga^1(\Om;A)$. This completes the proof.
\end{proof}

\begin{corollary}\label{01.30.C1}
	Let 
	\begin{equation*}
		H_\Ga^1(\Om)=\left\{u\in H^1(\Om)\colon u=0 \text{ on } \pt\Om - \Ga_2^0 \text{ in the trace sense}\right\}. 
	\end{equation*}
	Then, $H_\Ga^1(\Om)$ is dense in $H_\Ga^1(\Om;A)$.
\end{corollary}

\begin{proof}
	Since $0 \leq x_2^\alpha \leq 1$ on $\Omega$, we have the continuous embedding $H^1(\Omega) \hookrightarrow H^1(\Omega;A)$, and thus $\mcD_\Ga(\ol\Om)\s H_\Ga^1(\Om) \s H_\Ga^1(\Om;A)$. The conclusion then follows directly from the definition of $H_\Ga^1(\Om;A)$ (or Lemma \ref{01.29.L1}).
\end{proof}

For the case $\al\in [1,2)$, we aim to establish a precise characterization of the Neumann boundary condition on $\Ga_2^0$ for the equation \eqref{01.27.1}. To this end, we introduce the classical trace operator
\begin{equation}\label{05.11.1}
	\ga: H_\Ga^1(\Om)\ra H_{00}^\f{1}{2}(\Ga_2^0)
\end{equation}
defined by extending
\begin{equation*}
	\ga u=u|_{\Ga_2^0} \quad \text{for all } u\in \mcD_\Ga(\ol \Om),
\end{equation*}
where $H_{00}^\f{1}{2}(\Ga_2^0)$ denotes the Lions-Magenes space (see \cite{Lions}) of functions in $H^\f{1}{2}(\Ga_2^0)$ whose extension by zero to $\R\ts\{0\}$ belongs to $H^\f{1}{2}(\R\ts\{0\})$.

\begin{lemma}\label{01.31.L3}
	The trace operator $\ga: H_\Ga^1(\Om)\ra H_{00}^{\frac{1}{2}}(\Gamma_2^0)$ defined in \eqref{05.11.1} is a bounded linear operator.
\end{lemma}

\begin{proof}
	By the classical trace theorem in Sobolev spaces (see, e.g., \cite[Chapter~1, Theorem~11.7]{Lions}), the restriction map $v \mapsto v|_{\Gamma_2^0}$ extends uniquely from $\mathcal{D}_\Gamma(\overline{\Omega})$ to a continuous and surjective linear operator $\gamma: H_\Gamma^1(\Omega) \to H_{00}^{\frac{1}{2}}(\Gamma_2^0)$. In particular, an equivalent norm on $H_{00}^{\frac{1}{2}}(\Gamma_2^0)$ is given by the quotient norm
	\begin{equation*}
		\|\phi\|_{H_{00}^{\frac{1}{2}}(\Gamma_2^0)} = \inf\left\{\|v\|_{H^1(\Omega)}\colon v \in H_\Gamma^1(\Omega),\, \gamma v = \phi\right\}.
	\end{equation*}
	It is straightforward to verify that $(H_{00}^{\frac{1}{2}}(\Gamma_2^0), \|\cdot\|_{H_{00}^{\frac{1}{2}}(\Gamma_2^0)})$ is a Banach space (in fact, a Hilbert space, since $\ker\gamma = H_0^1(\Omega)$ is a closed subspace of $H_\Gamma^1(\Omega)$). Moreover, for any $u \in H_\Gamma^1(\Omega)$, taking $v = u$ in the infimum immediately yields
	\begin{equation*}
		\|\gamma u\|_{H_{00}^{\frac{1}{2}}(\Gamma_2^0)} \leq \|u\|_{H^1(\Omega)},
	\end{equation*}
	which proves that $\gamma$ is a bounded linear operator. This completes the proof.
\end{proof}

\begin{remark}\label{02.01.R1}
	It is worth noting that $C_0^{\infty}(\Gamma_2^0)$ is dense in $H_{00}^{\frac{1}{2}}(\Gamma_2^0)$. Indeed, for any $\phi \in H_{00}^{\frac{1}{2}}(\Gamma_2^0)$, there exists $u \in H_\Gamma^1(\Omega)$ such that $\gamma u = \phi$ (see, e.g., \cite[Chapter~1, Theorem~11.7]{Lions}). For any $\e > 0$, by the definition of $H_\Gamma^1(\Omega)$, there exists $u_{\e} \in \mathcal{D}_\Gamma(\overline{\Omega})$ such that
	\begin{equation*}
		\|u_{\e} - u\|_{H^1(\Omega)} < \e.
	\end{equation*}
	Since $\gamma u_{\e} = u_\e|_{\Gamma_2^0} \in C_0^{\infty}(\Gamma_2^0)$, it follows from Lemma \ref{01.31.L3} that
	\begin{equation*}
		\|\gamma u_{\e} - \phi\|_{H_{00}^{\frac{1}{2}}(\Gamma_2^0)} = \|\gamma u_{\e} - \gamma u\|_{H_{00}^{\frac{1}{2}}(\Gamma_2^0)} \leq \|u_{\e} - u\|_{H^1(\Omega)} < \e,
	\end{equation*}
	which proves the density of $C_0^{\infty}(\Gamma_2^0)$ in $H_{00}^{\frac{1}{2}}(\Gamma_2^0)$.
\end{remark}

For the degenerate parabolic equation \eqref{01.27.1}, to establish the unique continuation property or observability, we need to introduce Hardy-like inequalities for the cases $\alpha \in (1,2)$ and $\alpha = 1$, which are unified in the following lemma. Similar Hardy-like inequalities can also be found in \cite{Cannarsa1}.

\begin{lemma}[Hardy-like inequalities]\label{01.28.L3}
	Let $u \in H_\Ga^1(\Om;A)$.
	
	(i) If $\alpha \in (1,2)$, then there holds
		\begin{equation}\label{02.08.1}
			\int_{\Omega} x_2^{\alpha - 2}u^2 \, \df x \leq \frac{4}{(\alpha - 1)^2}\int_{\Omega} x_2^{\alpha} \left|\frac{\partial u}{\partial x_2}\right|^2 \, \df x.
		\end{equation}
		
		(ii) If $\alpha = 1$, then there holds
		\begin{equation}\label{02.08.1b}
			\int_\Omega u^2\, \df x\leq 4\int_\Omega x_2\left|\frac{\partial u}{\partial x_2}\right|^2\, \df x.
		\end{equation}
		Moreover, for any $\beta>0$ and $\lambda>0$, there exists a constant $C(\beta,\lambda)>0$ depending only on $\beta$ and $\lambda$ such that
		\begin{equation}\label{02.08.2}
			\begin{split} 
			\lambda\int_\Omega x_2^{-1+\beta}u^2\, \df x
			&\leq \int_\Omega x_2 \left|\frac{\partial u}{\partial x_2}\right|^2\, \df x+C(\beta,\lambda)\int_\Omega u^2\, \df x\\
			&\leq \big(1+4C(\beta,\lambda)\big)\int_\Omega x_2\left|\frac{\partial u}{\partial x_2}\right|^2\, \df x.
			\end{split} 
		\end{equation} 
\end{lemma}

\begin{proof}
	{\rm (i)} Let $\alpha \in (1,2)$. By the definition of $H_\Ga^1(\Om;A)$ and Fatou's lemma, it suffices to establish \eqref{02.08.1} for $u \in \mathcal{D}_\Ga(\overline{\Omega})$. Since $u(x_1,1)=0$ for all $x_1\in (0,1)$, applying H\"older's inequality gives
	\begin{equation*}
		\begin{split} 
			|u(x_1,x_2)|^2
			&= \left|\int_{x_2}^1\frac{\partial u}{\partial x_2} (x_1,s) \, \df s\right|^2 \leq \left(\int_{x_2}^1s^{\frac{\alpha + 1}{2}}\left|\frac{\partial u}{\partial x_2}(x_1,s)\right|^2 \, \df s\right)\left(\int_{x_2}^1 s^{-\frac{\alpha + 1}{2}} \, \df s\right)\\
			&\leq \frac{2}{\alpha - 1} x_2^{-\frac{\alpha - 1}{2}} \int_{x_2}^1s^{\frac{\alpha + 1}{2}}\left|\frac{\partial u}{\partial x_2}(x_1,s)\right|^2 \, \df s.
		\end{split}
	\end{equation*}
	Multiplying both sides by $x_2^{\alpha - 2}$, integrating with respect to $x_2$ over $(0,1)$, and changing the order of integration via Fubini's theorem, we obtain
	\begin{equation*}
		\begin{split}
			\int_0^1 x_2^{\alpha - 2}|u(x_1,x_2)|^2 \, \df x_2
			&\leq \frac{2}{\alpha - 1}\int_0^1\left(\int_{x_2}^1 s^{\frac{\alpha + 1}{2}}\left|\frac{\partial u}{\partial x_2}(x_1,s)\right|^2 \, \df s\right)x_2^{\frac{\alpha - 3}{2}} \, \df x_2\\
			&=\frac{4}{(\alpha - 1)^2}\int_0^1 s^{\alpha} \left|\frac{\partial u}{\partial x_2}(x_1,s)\right|^2 \, \df s.
		\end{split}
	\end{equation*}
	Integrating with respect to $x_1 \in (0,1)$ yields \eqref{02.08.1}.
	
	{\rm (ii)} Now let $\alpha = 1$ and $u\in H_\Ga^1(\Om;A)$. Since $0 < x_2 < 1$ on $\Omega$, we have $\int_\Omega x_2 u^2\, \df x\leq \int_\Omega u^2\, \df x$ and
	\begin{equation*}
		\begin{split}
			\int_\Omega |\nabla (x_2 u^2)|\, \df x
			&=2\int_\Omega |u|\left|\left(x_2\frac{\partial u}{\partial x_1},\, u+x_2\frac{\partial u}{\partial x_2}\right)\right|\, \df x\\
			&\leq C\int_\Omega u^2\, \df x+C\int_\Omega A\nabla u\cdot \nabla u\, \df x<+\infty, 
		\end{split}
	\end{equation*}
	where the positive constants $C$ are absolute. 
	Furthermore, by the density of $\mathcal{D}_\Ga(\overline{\Omega})$ in $H_\Ga^1(\Om;A)$ (or Lemma \ref{01.29.L1}) and the vanishing weight $(x_2u^2)|_{x_2=0}=0$, we have $x_2 u^2\in W_0^{1,1}(\Omega)$, and hence $\int_\Omega \frac{\partial}{\partial x_2}(x_2 u^2)\,\df x = 0$. Using Young's inequality, we deduce that
	\begin{equation*}
		\begin{split}
			\int_\Omega u^2\, \df x
			&=\int_\Omega \frac{\partial x_2}{\partial x_2}u^2\, \df x=\int_\Omega \frac{\partial}{\partial x_2}\left(x_2 u^2\right)\, \df x-2\int_\Omega x_2 u\frac{\partial u}{\partial x_2}\, \df x\\
			&\leq \frac{1}{2}\int_\Omega x_2 u^2\, \df x + 2\int_\Omega x_2\left|\frac{\partial u}{\partial x_2}\right|^2\, \df x \leq \frac{1}{2}\int_\Omega u^2\, \df x + 2\int_\Omega x_2\left|\frac{\partial u}{\partial x_2}\right|^2\, \df x,
		\end{split}
	\end{equation*}
	which implies \eqref{02.08.1b}.
	
	Finally, for any $\beta>0$, $\lambda>0$, and $\delta\in (0,\frac{1}{4})$, denote $\Omega_\delta = (0,1)\times(\delta,1)$ and $\Gamma_2^\delta = (0,1)\times\{\delta\}$. Since $u \in H^1(\Omega_\delta)$ with $u=0$ on $\partial\Omega_\delta - \Gamma_2^\delta$, expanding the nonnegative integral
	\begin{equation*}
		0\leq\int_{\Omega_\delta}\left(x_2^{\frac{1}{2}}\frac{\partial u}{\partial x_2}+x_2^{\frac{-1+\beta}{2}}u\right)^2\, \df x
		=\int_{\Omega_\delta} x_2 \left(\frac{\partial u}{\partial x_2}\right)^2\, \df x+\int_{\Omega_\delta} x_2^{-1+\beta} u^2\, \df x+2\int_{\Omega_\delta} x_2^{\frac{\beta}{2}}u\frac{\partial u}{\partial x_2}\, \df x
	\end{equation*}
	and integrating the last term by parts with respect to $x_2$ gives
	\begin{equation*}
		\begin{split}
			0
			&\leq \int_{\Omega_\delta}x_2\left(\frac{\partial u}{\partial x_2}\right)^2\, \df x+\int_{\Omega_\delta}x_2^{-1+\beta}u^2\, \df x -\int_{\Gamma_2^\delta}x_2^{\frac{\beta}{2}}u^2\, \df x_1-\frac{\beta}{2}\int_{\Omega_\delta} x_2^{-1+\frac{\beta}{2}}u^2\, \df x.
		\end{split}
	\end{equation*}
	Rearranging terms, we obtain
	\begin{equation*}
		\begin{split}
			&\int_{\Gamma_2^\delta}x_2^{\frac{\beta}{2}}u^2\, \df x_1+\lambda\int_{\Omega_\delta} x_2^{-1+\beta}u^2\, \df x\\
			&\leq \int_{\Omega_\delta} x_2\left(\frac{\partial u}{\partial x_2}\right)^2\, \df x+(\lambda+1)\int_{\Omega_\delta} x_2^{-1+\beta}u^2\, \df x-\frac{\beta}{2}\int_{\Omega_\delta} x_2^{-1+\frac{\beta}{2}}u^2\, \df x\\
			&= \int_{\Omega_\delta} x_2\left(\frac{\partial u}{\partial x_2}\right)^2\, \df x+\int_{\Omega_\delta} \left((\lambda+1)x_2^{\frac{\beta}{2}}-\frac{\beta}{2}\right)x_2^{-1+\frac{\beta}{2}}u^2\, \df x.
		\end{split}
	\end{equation*}
	Note that $(\lambda+1)x_2^{\frac{\beta}{2}}-\frac{\beta}{2}\leq 0$ for all $x_2\in \left[0, \left(\frac{\beta}{2(\lambda+1)}\right)^{\frac{2}{\beta}}\right]$. Setting
	\begin{equation*}
		a = \min\left\{1, \left(\frac{\beta}{2(\lambda + 1)}\right)^{\frac{2}{\beta}}\right\},\quad C(\beta, \lambda) = \sup_{x_2 \in (a, 1)} \left[\left((\lambda + 1)x_2^{\frac{\beta}{2}} - \frac{\beta}{2}\right)x_2^{-1 + \frac{\beta}{2}}\right] < +\infty,
	\end{equation*}
	we drop the nonnegative boundary integral on $\Gamma_2^\delta$ and split the domain of integration to get
	\begin{equation*}
		\lambda \int_{\Omega_\delta} x_2^{-1 + \beta} u^2 \, \df x \leq \int_{\Omega_\delta} x_2 \left(\frac{\partial u}{\partial x_2}\right)^2 \, \df x + C(\beta, \lambda) \int_{(0,1)\times(a,1)} u^2 \, \df x.
	\end{equation*}
	Passing to the limit as $\delta \to 0^+$ via the monotone convergence theorem and combining with \eqref{02.08.1b}, we arrive at \eqref{02.08.2}. This completes the proof.
\end{proof}

\begin{remark}\label{11.14.R1}
	From Lemma \ref{01.28.L3}, for each $u\in H_\Ga^1(\Om;A)$, we have 
	\begin{equation}\label{11.14.7}
		\int_\Om u^2\,\df x\leq C_P\int_\Om x_2^\al \left|\f{\pt u}{\pt x_2}\right|^2\df x\leq C_P\int_\Om \nabla u\cdot A\nabla u\,\df x, 
	\end{equation}
	where the positive constant $C_P$ depends only on $\al$. This establishes the weighted Poincar\'e inequality in $H_\Ga^1(\Om;A)$, which implies that $\left(\int_\Om \nabla u\cdot A\nabla u\,\df x\right)^{\f{1}{2}}$ is an equivalent norm on $H_\Ga^1(\Om;A)$. Hereafter, we equip $H_\Ga^1(\Om;A)$ with the inner product and norm
	\begin{equation*}
		(u,v)_{H_\Ga^1(\Om;A)} = \int_\Om \nabla u\cdot A\nabla v\,\df x, \quad \|u\|_{H_\Ga^1(\Om;A)}=\left(\int_\Om \nabla u\cdot A\nabla u\,\df x\right)^{\f{1}{2}}.
	\end{equation*}
\end{remark}

\begin{lemma}\label{05.09.L1}
	The embedding $H_\Ga^1(\Omega; A)\hookrightarrow L^2(\Omega)$ is compact.
\end{lemma}

\begin{proof}
	For every $\delta\in (0,\frac{1}{4})$, since $\delta^\alpha \leq x_2^\alpha \leq 1$ on $\Omega_\delta = (0,1)\times(\delta,1)$, we have $H^1(\Omega_\delta; A)=H^1(\Omega_\delta)$ with equivalent norms. By the Rellich-Kondrachov compact embedding theorem, the embedding $H^1(\Omega_\delta)\hookrightarrow L^2(\Omega_\delta)$ is compact.
	
	Next, we estimate the $L^2$-norm of any $u \in H_\Ga^1(\Omega; A)$ on the boundary layer $\Omega-\Omega_\delta = (0,1)\times(0,\delta]$.
	\begin{itemize}
		\item For $\alpha = 1$, applying \eqref{02.08.2} in Lemma \ref{01.28.L3} with $\beta = \frac{1}{2}$ and $\lambda = 1$, we obtain
		\begin{equation*}
			\int_{\Omega-\Omega_\delta} u^2\, \df x
			= \int_{\Omega-\Omega_\delta} x_2^{\frac{1}{2}} x_2^{-\frac{1}{2}} u^2\, \df x
			\leq \delta^{\frac{1}{2}} \int_\Omega x_2^{-\frac{1}{2}} u^2\, \df x
			\leq C\delta^{\frac{1}{2}} \int_\Omega x_2\left|\frac{\partial u}{\partial x_2}\right|^2 \df x.
		\end{equation*}
		\item For $\alpha\in (1,2)$, applying \eqref{02.08.1} in Lemma \ref{01.28.L3}, we have
		\begin{equation*}
			\int_{\Omega-\Omega_\delta} u^2\, \df x
			= \int_{\Omega-\Omega_\delta} x_2^{2-\alpha} x_2^{\alpha-2} u^2\, \df x
			\leq \delta^{2-\alpha} \int_\Omega x_2^{\alpha-2} u^2\, \df x
			\leq \frac{4\delta^{2-\alpha}}{(\alpha-1)^2} \int_\Omega x_2^\alpha \left|\frac{\partial u}{\partial x_2}\right|^2 \df x.
		\end{equation*}
	\end{itemize}
	In both cases ($\alpha \in [1,2)$), there exist constants $C(\alpha) > 0$ and $\theta(\alpha) := \min\{\frac{1}{2}, 2-\alpha\} > 0$ such that
	\begin{equation}\label{05.09.3}
		\|u\|_{L^2(\Omega\setminus\Omega_\delta)}^2 \leq C(\alpha)\delta^{\theta(\alpha)} \|u\|_{H_\Ga^1(\Omega; A)}^2, \text{ for all } u \in H_\Ga^1(\Omega; A) \text{ and } \delta \in \left(0, \frac{1}{4}\right).
	\end{equation}
	
	Now, let $\{u_n\}_{n\in\mathbb{N}}\s  H_\Ga^1(\Omega; A)$ be a bounded sequence, say $\|u_n\|_{H_\Ga^1(\Omega; A)} \leq M$ for all $n \in \mathbb{N}$. Since $H_\Ga^1(\Omega; A)$ is a Hilbert space, up to a subsequence (still denoted by $\{u_n\}$), there exists $u_0\in H_\Ga^1(\Omega; A)$ such that $u_n\ra u_0$ weakly in $H_\Ga^1(\Omega; A)$. By replacing $u_n$ with $u_n - u_0$, we may assume without loss of generality that $u_0 = 0$.
	
	For each integer $k \geq 1$, by \eqref{05.09.3} we can choose $\delta_k \in (0,\frac{1}{4})$ sufficiently small such that $\|u_n\|_{L^2(\Omega-\Omega_{\delta_k})} < \frac{1}{2k}$ uniformly for all $n \in \mathbb{N}$. Since $u_n \ra 0$ weakly in $H^1(\Omega_{\delta_k})$ and the embedding $H^1(\Omega_{\delta_k}) \hookrightarrow L^2(\Omega_{\delta_k})$ is compact, we have $u_n \to 0$ strongly in $L^2(\Omega_{\delta_k})$ as $n\to\infty$. Thus, we can inductively select indices $n_1 < n_2 < \cdots < n_k < \cdots$ such that $\|u_{n_k}\|_{L^2(\Omega_{\delta_k})} < \frac{1}{2k}$, which yields
	\begin{equation*}
		\|u_{n_k}\|_{L^2(\Omega)} \leq \|u_{n_k}\|_{L^2(\Omega_{\delta_k})} + \|u_{n_k}\|_{L^2(\Omega-\Omega_{\delta_k})} < \frac{1}{k}.
	\end{equation*}
	Hence $u_{n_k} \to 0$ strongly in $L^2(\Omega)$ as $k \to \infty$. This completes the proof of the lemma.
\end{proof}

\subsection{Weighted divergence space}\label{S2.2}

To derive the Neumann boundary condition and Green's formula for the degenerate equation \eqref{01.27.1}, we introduce appropriate weighted divergence spaces, analogous to those discussed in \cite{Alabau,Cannarsa1}. First, we define the classical divergence space
\begin{equation*}
	H_{\Div}(\Om)
	=\left\{w\in [L^2(\Om)]^2\colon \int_\Om |\Div w|^2\df x<\infty\right\},
\end{equation*}
equipped with the inner product
\begin{equation*}
	(w,\wt w)_{H_{\Div}(\Om)}=\int_\Om w\cdot \wt w\df x+\int_\Om (\Div w)(\Div \wt w)\df x.
\end{equation*}
Additionally, we introduce the weighted divergence space
\begin{equation*}
	H_{\Div}(\Om; A^{-1})
	=\left\{w\in [L^2(\Om)]^2\colon A^{-1}w\cdot w\in L^1(\Om),\ \Div w \in L^2(\Om)\right\},
\end{equation*}
endowed with the inner product
\begin{equation*}
	(w,\wt w)_{H_{\Div}(\Om;A^{-1})}=\int_\Om A^{-1}w\cdot \wt w\df x+\int_\Om (\Div w)(\Div \wt w)\df x.
\end{equation*}
Since $0 < x_2^\alpha < 1$ on $\Omega$, we have $|w|^2 \leq A^{-1}w \cdot w$ almost everywhere in $\Omega$, and thus the embedding $H_{\Div}(\Om;A^{-1})\hra H_{\Div}(\Om)$ is continuous.

\begin{lemma}\label{01.30.L2}
	The space $(H_{\Div}(\Om),(\cdot,\cdot)_{H_{\Div}(\Om)})$ constitutes a Hilbert space, and $[C^\iy(\ol\Om)]^2$ is dense in $H_{\Div}(\Om)$.
\end{lemma}

\begin{proof}
	We divide the proof into two steps.
	
	{\it Step 1}.  Completeness of $H_{\Div}(\Om)$
	
	It is straightforward to verify that $(\cdot, \cdot)_{H_{\Div}(\Om)}$ defines an inner product on $H_{\Div}(\Om)$. Let $\{w_n\}_{n\in\mathbb{N}} \s  H_{\Div}(\Omega)$ be a Cauchy sequence. Then there exist $w_0 \in [L^2(\Omega)]^2$ and $\widetilde{w}_0 \in L^2(\Omega)$ such that $w_n \to w_0$ strongly in $[L^2(\Omega)]^2$ and $\Div w_n \to \widetilde{w}_0$ strongly in $L^2(\Omega)$ as $n\to\infty$. Consequently, for every $\psi \in C_0^\infty(\Omega)$, we obtain
	\begin{equation*}
		\begin{split}
			\int_\Omega \widetilde{w}_0 \psi \, \df x
			&= \lim_{n\to\infty} \int_\Omega (\Div w_n) \psi \, \df x = -\lim_{n\to\infty} \int_\Omega w_n \cdot \nabla \psi \, \df x \\
			&= -\int_\Omega w_0 \cdot \nabla \psi \, \df x = \int_\Omega (\Div w_0) \psi \, \df x,
		\end{split}
	\end{equation*}
	which implies $\widetilde{w}_0 = \Div w_0$ in the sense of distributions, and hence $w_0 \in H_{\Div}(\Om)$ with $w_n \to w_0$ in $H_{\Div}(\Om)$.
	
	{\it Step 2}.  Density of $[C^\iy(\ol\Om)]^2$ in $H_{\Div}(\Om)$.
	
	For any $w = (w_1, w_2) \in H_{\Div}(\Om)$, we first extend $w$ across the horizontal boundaries $x_2=0$ and $x_2=1$ by defining $E_2 w = ((E_2 w)_1, (E_2 w)_2)$ on $(0,1)\times (-1,2)$ via
	\begin{equation*}
		\begin{split} 
		(E_2 w)_1(x_1,x_2)
		&=
		\begin{cases}
			w_1(x_1,x_2), & x_2\in (0,1),\\
			-w_1(x_1,-x_2), & x_2\in (-1,0),\\
			-w_1(x_1,2-x_2), & x_2\in (1,2),
		\end{cases}\\
		(E_2 w)_2(x_1,x_2)
		&=
		\begin{cases}
			w_2(x_1,x_2), & x_2\in (0,1),\\
			w_2(x_1,-x_2), & x_2\in (-1,0),\\
			w_2(x_1,2-x_2), & x_2\in (1,2).
		\end{cases}
		\end{split} 
	\end{equation*}
	To verify that $E_2 w \in H_{\Div}((0,1)\times(-1,2))$, let $\psi \in C_0^\infty((0,1)\times(-1,2))$. By changing variables ($y_2 = -x_2$ on $(-1,0)$ and $y_2 = 2-x_2$ on $(1,2)$), we have
	\begin{equation*}
		\begin{split}
			&-\int_{(0,1)\times(-1,2)} E_2 w \cdot \nabla \psi \, \df x\\
			&= -\int_0^1 \int_0^1 \Big[ w_1(x_1,y_2)\partial_{x_1}\big(\psi(x_1,y_2) - \psi(x_1,-y_2) - \psi(x_1,2-y_2)\big) \\
			&\hspace{3cm} + w_2(x_1,y_2)\partial_{y_2}\big(\psi(x_1,y_2) - \psi(x_1,-y_2) - \psi(x_1,2-y_2)\big) \Big] \df y_2 \df x_1.
		\end{split}
	\end{equation*}
	Notice that the test function $\Phi(x_1,y_2) := \psi(x_1,y_2) - \psi(x_1,-y_2) - \psi(x_1,2-y_2)$ belongs to $C^\infty(\ol\Om)$ and vanishes on $\partial\Omega$ (as $\Phi(x_1,0) = -\psi(x_1,2)=0$ and $\Phi(x_1,1) = -\psi(x_1,-1)=0$). Since $C_0^\infty(\Om)$ is dense in $H_0^1(\Om)$, integration by parts gives
	\begin{equation*}
		-\int_{(0,1)\times(-1,2)} E_2 w \cdot \nabla \psi \, \df x = \int_\Om (\Div w)(x_1,y_2) \Phi(x_1,y_2) \, \df y = \int_{(0,1)\times(-1,2)} g(x_1,x_2)\psi(x_1,x_2) \, \df x,
	\end{equation*}
	where
	\begin{equation*}
		g(x_1,x_2) =
		\begin{cases}
			(\Div w)(x_1,x_2), & x_2\in (0,1),\\
			-(\Div w)(x_1,-x_2), & x_2\in (-1,0),\\
			-(\Div w)(x_1,2-x_2), & x_2\in (1,2),
		\end{cases}
	\end{equation*}
	belongs to $L^2((0,1)\times(-1,2))$. Hence $E_2 w \in H_{\Div}((0,1)\times(-1,2))$ with $\Div(E_2 w) = g$.
	
	Similarly, we extend $v := E_2 w$ across the vertical boundaries $x_1=0$ and $x_1=1$ to $(-1,2)^2$ by setting $E_1 v = ((E_1 v)_1, (E_1 v)_2)$ via
	\begin{equation*}
		\begin{split} 
		(E_1 v)_1(x_1,x_2)
		&=
		\begin{cases}
			v_1(x_1,x_2), & x_1\in (0,1),\\
			v_1(-x_1,x_2), & x_1\in (-1,0),\\
			v_1(2-x_1,x_2), & x_1\in (1,2),
		\end{cases}\\
		(E_1 v)_2(x_1,x_2)
		&=
		\begin{cases}
			v_2(x_1,x_2), & x_1\in (0,1),\\
			-v_2(-x_1,x_2), & x_1\in (-1,0),\\
			-v_2(2-x_1,x_2), & x_1\in (1,2).
		\end{cases}
		\end{split} 
	\end{equation*}
	By the same argument, $\widetilde{w} := E_1 E_2 w \in H_{\Div}((-1,2)^2)$ and $\widetilde{w}|_\Om = w$. Extending $\widetilde{w}$ by zero outside $(-1,2)^2$, we still denote it by $\widetilde{w} \in [L^2(\mathbb{R}^2)]^2$.
	
	Now, let $\zeta\in C_0^{\infty}(\mathbb{R}^2)$ be the standard symmetric mollifier supported in $\{x\in\R^2\colon |x|<1\}$ with $\int_{\mathbb{R}^2}\zeta\,\df x = 1$, and set $\zeta_{\e}(x)=\e^{-2}\zeta(\e^{-1}x)$ for $\e\in (0,\frac{1}{4})$. Define $w^\e = \widetilde{w} * \zeta_\e \in [C^\infty(\mathbb{R}^2)]^2$. For any $x \in \ol\Om$ and $\e \in (0,\frac{1}{4})$, since $x-y \in (-1,2)^2$ whenever $|y|<\e$, we have
	\begin{equation*}
		\Div w^\e(x) = \int_{\mathbb{R}^2} (\Div \widetilde{w})(x-y) \zeta_\e(y) \, \df y = \big((\Div \widetilde{w}) * \zeta_\e\big)(x) \quad \text{in } \Om.
	\end{equation*}
	By the standard properties of mollifiers (see, e.g., \cite[Appendix C.4]{Evans}), $w^\e \to \widetilde{w} = w$ strongly in $[L^2(\Om)]^2$ and $\Div w^\e \to \Div \widetilde{w} = \Div w$ strongly in $L^2(\Om)$ as $\e\to 0^+$. Thus $w^\e|_{\ol\Om} \in [C^\infty(\ol\Om)]^2$ converges to $w$ strongly in $H_{\Div}(\Om)$. This completes the proof of the lemma.
\end{proof}

\begin{corollary}\label{01.31.C1}
	The space $\left(H_{\Div}(\Omega; A^{-1}),\, (\cdot, \cdot)_{H_{\Div}(\Omega; A^{-1})}\right)$ constitutes a Hilbert space.
\end{corollary}

\begin{proof}
	First, it is straightforward to verify that $\left(H_{\Div}(\Omega; A^{-1}),\, (\cdot, \cdot)_{H_{\Div}(\Omega; A^{-1})}\right)$ forms an inner product space. Let $\{w_n\}_{n \in \mathbb{N}} \s  H_{\Div}(\Omega; A^{-1})$ be a Cauchy sequence. Since $0 < x_2^\alpha < 1$ on $\Omega$, we have
	\begin{equation*}
		\int_{\Omega} |w_n - w_m|^2 \, \df x \leq \int_{\Omega} A^{-1}(w_n - w_m) \cdot (w_n - w_m) \, \df x \rightarrow 0  \text{ as } n,m \to \infty.
	\end{equation*}
	Thus $\{w_n\}_{n\in\mathbb{N}}$ is also a Cauchy sequence in $H_{\Div}(\Omega)$, and by Lemma \ref{01.30.L2} there exists $w_0 \in H_{\Div}(\Omega)$ such that $w_n \rightarrow w_0$ strongly in $H_{\Div}(\Omega)$. Furthermore, since $\{A^{-\frac{1}{2}}w_n\}_{n\in\mathbb{N}}$ is a Cauchy sequence in $[L^2(\Omega)]^2$ (where $A^{-\frac{1}{2}} = \diag(1, x_2^{-\frac{\alpha}{2}})$), there exists $\widetilde{w}_0 \in [L^2(\Omega)]^2$ such that $A^{-\frac{1}{2}} w_n \rightarrow \widetilde{w}_0$ strongly in $[L^2(\Omega)]^2$. Consequently, for every $\psi \in [C_0^{\infty}(\Omega)]^2$, noting that $A^{-\frac{1}{2}}\psi \in [C_0^{\infty}(\Omega)]^2$, we have
	\begin{equation*}
		\begin{split}
			\int_{\Omega} \widetilde{w}_0 \cdot \psi \, \df x
			&= \lim_{n \rightarrow \infty} \int_{\Omega} A^{-\frac{1}{2}} w_n \cdot \psi \, \df x = \lim_{n \rightarrow \infty} \int_{\Omega} w_n \cdot A^{-\frac{1}{2}} \psi \, \df x \\
			&= \int_{\Omega} w_0 \cdot A^{-\frac{1}{2}} \psi \, \df x = \int_{\Omega} A^{-\frac{1}{2}} w_0 \cdot \psi \, \df x.
		\end{split}
	\end{equation*}
	Hence, $\widetilde{w}_0 = A^{-\frac{1}{2}} w_0$ almost everywhere in $\Omega$, so that $A^{-1}w_0 \cdot w_0 = |\widetilde{w}_0|^2 \in L^1(\Omega)$ and
	\begin{equation*}
		\int_\Omega A^{-1}(w_n - w_0)\cdot(w_n - w_0)\,\df x = \|A^{-\frac{1}{2}}w_n - \widetilde{w}_0\|_{[L^2(\Omega)]^2}^2 \to 0  \text{ as } n\to\infty.
	\end{equation*}
	Combined with $\Div w_n \to \Div w_0$ in $L^2(\Omega)$, this establishes that $w_0 \in H_{\Div}(\Omega; A^{-1})$ and $w_n \rightarrow w_0$ strongly in $H_{\Div}(\Omega; A^{-1})$. This completes the proof.
\end{proof}

We now define the normal trace operator
\begin{equation}\label{02.01.6}
	\gamma_\nu: H_{\Div}(\Omega) \rightarrow \big(H_{00}^{\frac{1}{2}}(\Gamma_2^0)\big)'
\end{equation}
as the unique continuous extension of
\begin{equation*}
	\gamma_\nu(w) = -w_2|_{\Gamma_2^0}, \text{ for all } w = (w_1, w_2) \in [C^{\infty}(\overline{\Omega})]^2,
\end{equation*}
where $(H_{00}^{\frac{1}{2}}(\Gamma_2^0))'$ denotes the topological dual space of $H_{00}^{\frac{1}{2}}(\Gamma_2^0)$ with respect to the pivot space $L^2(\Gamma_2^0)$.

\begin{lemma}\label{01.31.L1}
	The normal trace operator 
	\begin{equation*}
		\gamma_\nu: H_{\Div}(\Om) \to \big(H_{00}^{\frac{1}{2}}(\Gamma_2^0)\big)'
	\end{equation*} defined in \eqref{02.01.6} is a bounded linear operator.
\end{lemma}

\begin{proof}
	For brevity, we set $X = H_{00}^{\frac{1}{2}}(\Gamma_2^0)$ and denote its dual space by $X'$. We divide the proof into three steps.
	
	{\it Step 1}.  Uniform bound on $[C^\iy(\ol\Om)]^2$.
	
	Let $w = (w_1, w_2) \in [C^\iy(\ol\Om)]^2$ and $\psi \in C_0^\iy(\Gamma_2^0)$. For any $v \in H_\Ga^1(\Om)$ satisfying $\gamma v = \psi$ on $\Gamma_2^0$ (and $v = 0$ on $\partial\Omega - \Gamma_2^0$), integration by parts and the Cauchy-Schwarz inequality yield
	\begin{equation*}
		\begin{split}
			\left|\llg \ga_\nu(w), \psi\rrg_{X', X}\right|
			&= \left|-\int_{\Gamma_2^0} w_2 \psi \, \df x_1\right| = \left|\int_{\Om} \left[w \cdot \nabla v + (\Div w)v\right] \df x\right| \\
			&\leq \left(\int_\Om |w|^2 \, \df x\right)^{\frac{1}{2}} \left(\int_\Om |\nabla v|^2 \, \df x\right)^{\frac{1}{2}} + \left(\int_\Om |\Div w|^2 \, \df x\right)^{\frac{1}{2}} \left(\int_\Om v^2 \, \df x\right)^{\frac{1}{2}} \\
			&\leq \|w\|_{H_{\Div}(\Om)} \|v\|_{H^1(\Om)}.
		\end{split}
	\end{equation*}
	Taking the infimum over all $v \in H_\Ga^1(\Om)$ with $\gamma v = \psi$ and applying Lemma \ref{01.31.L3}, we obtain
	\begin{equation}\label{02.02.1}
		\left|\llg \ga_\nu(w), \psi\rrg_{X', X}\right| \leq \|w\|_{H_{\Div}(\Om)} \|\psi\|_{X}.
	\end{equation}
	Since $C_0^\iy(\Gamma_2^0)$ is dense in $X$ by Remark \ref{02.01.R1}, it follows from \eqref{02.02.1} that $\ga_\nu(w)$ uniquely extends to a continuous linear functional on $X$ satisfying
	\begin{equation}\label{02.01.2}
		\|\ga_\nu(w)\|_{X'} = \sup_{\|\psi\|_{X}\leq 1} \left|\llg \ga_\nu(w), \psi\rrg_{X', X}\right| \leq \|w\|_{H_{\Div}(\Om)}.
	\end{equation}
	
	{\it Step 2}. Continuous extension to $H_{\Div}(\Om)$.
	
	For any $w \in H_{\Div}(\Om)$, by Lemma \ref{01.30.L2} there exists a sequence $\{w_n\}_{n\in\N} \subset [C^\iy(\ol\Om)]^2$ such that $\|w_n - w\|_{H_{\Div}(\Om)} \to 0$ as $n\to\infty$. By \eqref{02.01.2}, $\{\ga_\nu(w_n)\}_{n\in\N}$ is a Cauchy sequence in the Banach space $X'$, and hence converges to a unique limit in $X'$, which we denote by $\ga_\nu(w)$. Specifically, for any $\psi \in C_0^\iy(\Gamma_2^0)$, we have
	\begin{equation}\label{02.01.1}
		\llg \ga_\nu(w), \psi \rrg_{X', X} = \lim_{n\to\infty} \llg \ga_\nu(w_n), \psi \rrg_{L^2(\Gamma_2^0), L^2(\Gamma_2^0)} = -\lim_{n\to\infty} \int_{\Gamma_2^0} w_{n,2}\psi \, \df x_1,
	\end{equation}
	where $w_n = (w_{n,1}, w_{n,2})$, and the limit is independent of the choice of the approximating sequence $\{w_n\}$. Passing to the limit as $n\to\infty$ in \eqref{02.01.2} (with $w$ replaced by $w_n$) yields
	\begin{equation*}
		\|\ga_\nu(w)\|_{X'} \leq \|w\|_{H_{\Div}(\Om)},  \text{ for all } w \in H_{\Div}(\Om).
	\end{equation*}
	
	{\it Step 3}.  Linearity.
	
	The linearity of $\ga_\nu: H_{\Div}(\Om) \to X'$ follows immediately from the linearity of the limit in \eqref{02.01.1}. This completes the proof.
\end{proof}

We define the bilinear form
\begin{equation*}
	\mathcal{T}: H_{\Div}(\Omega) \times H_\Ga^1(\Omega) \to \mathbb{R}, \quad \mathcal{T}(w, v) = \int_{\Omega} \left[ (\Div w) v + w \cdot \nabla v \right] \df x.
\end{equation*}

\begin{lemma}[Green's formula]\label{01.31.L2}
	For all $w \in H_{\Div}(\Omega)$ and $v \in H_\Ga^1(\Omega)$, the following identity holds:
	\begin{equation*}
		\mathcal{T}(w, v) = \llg \gamma_\nu(w), \gamma(v) \rrg_{(H_{00}^{\frac{1}{2}}(\Gamma_2^0))',\, H_{00}^{\frac{1}{2}}(\Gamma_2^0)}.
	\end{equation*}
\end{lemma}

\begin{proof}
	By the density of smooth functions (Lemma \ref{01.30.L2} and the definition of $H_\Ga^1(\Omega)$), there exist sequences $\{w_n\}_{n \in \mathbb{N}} \s  [C^{\infty}(\overline{\Omega})]^2$ and $\{v_n\}_{n \in \mathbb{N}} \s  \mathcal{D}_\Ga(\overline{\Omega})$ such that
	\begin{equation}\label{02.01.4}
		w_n \to w \text{ in } H_{\Div}(\Omega) \mbox{ and } v_n \to v \text{ in } H_\Ga^1(\Omega) \text{ as } n\to\infty.
	\end{equation}
	Since $v_n = 0$ on $\partial\Omega - \Gamma_2^0$, applying the divergence theorem on $\Omega$ yields
	\begin{equation*}
		\begin{split}
			\mathcal{T}(w, v)
			&= \int_{\Omega} \left[ (\Div w) v + w \cdot \nabla v \right] \df x = \lim_{n \to \infty} \int_{\Omega} \left[ (\Div w_n) v_n + w_n \cdot \nabla v_n \right] \df x \\
			&= \lim_{n \to \infty} \int_{\Omega} \Div(w_n v_n) \, \df x = -\lim_{n \to \infty} \int_{\Gamma_2^0} w_{n,2} v_n \, \df x_1 \\
			&= \lim_{n \to \infty} \llg \gamma_\nu(w_n), \gamma(v_n) \rrg_{(H_{00}^{\frac{1}{2}}(\Gamma_2^0))',\, H_{00}^{\frac{1}{2}}(\Gamma_2^0)} = \llg \gamma_\nu(w), \gamma(v) \rrg_{(H_{00}^{\frac{1}{2}}(\Gamma_2^0))',\, H_{00}^{\frac{1}{2}}(\Gamma_2^0)},
		\end{split}
	\end{equation*}
	where $w_n = (w_{n,1}, w_{n,2})$. Here, the last equality follows from the continuity of the bounded linear operators $\gamma_\nu$ and $\gamma$ established in Lemmas \ref{01.31.L1} and \ref{01.31.L3}. This completes the proof of the lemma.
\end{proof}

For every $\delta \in (0, \frac{1}{4})$, we denote the truncated subdomain and its bottom boundary by
\begin{equation}\label{05.11.2}
	\Omega_{\delta} = (0,1) \times (\delta, 1), \quad \Gamma_2^{\delta} = (0,1) \times \{\delta\}.
\end{equation}
Analogous to the definitions in \eqref{05.11.1} and \eqref{02.01.6}, we introduce the trace operator
\begin{equation*}
	\gamma^{\delta}: H_\Ga^1(\Omega) \to H_{00}^{\frac{1}{2}}(\Gamma_2^{\delta})
\end{equation*}
as the continuous extension of
\begin{equation*}
	\gamma^{\delta} u = u|_{\Gamma_2^{\delta}}, \text{ for all } u \in \mathcal{D}_\Ga(\overline{\Omega}),
\end{equation*}
and the normal trace operator
\begin{equation*}
	\gamma_\nu^{\delta}: H_{\Div}(\Omega) \to \big(H_{00}^{\frac{1}{2}}(\Gamma_2^{\delta})\big)'
\end{equation*}
as the continuous extension of
\begin{equation*}
	\gamma_\nu^{\delta}(w) = -w_2|_{\Gamma_2^{\delta}}, \text{ for all } w = (w_1, w_2) \in [C^{\infty}(\overline{\Omega})]^2.
\end{equation*}
Additionally, we define the truncated bilinear form
\begin{equation*}
	\mathcal{T}^{\delta}: H_{\Div}(\Omega) \times H_\Ga^1(\Omega) \to \mathbb{R}, \quad \mathcal{T}^{\delta}(w, v) = \int_{\Omega_{\delta}} \left[ (\Div w) v + w \cdot \nabla v \right] \df x.
\end{equation*}
By employing arguments completely analogous to those used in the proofs of Lemmas \ref{01.31.L3}, \ref{01.31.L1}, and \ref{01.31.L2} on $\Omega_\delta$, we obtain the following properties:
\begin{itemize}
	\item $\gamma^{\delta}: H_\Ga^1(\Omega) \to H_{00}^{\frac{1}{2}}(\Gamma_2^{\delta})$ is a bounded linear operator;
	\item $\gamma_\nu^{\delta}: H_{\Div}(\Omega) \to \big(H_{00}^{\frac{1}{2}}(\Gamma_2^{\delta})\big)'$ is a bounded linear operator;
	\item for all $w \in H_{\Div}(\Omega)$ and $v \in H_\Ga^1(\Omega)$, the following Green's formula holds:
	\begin{equation*}
		\mathcal{T}^{\delta}(w, v) = \llg \gamma_\nu^{\delta}(w), \gamma^{\delta}(v) \rrg_{(H_{00}^{\frac{1}{2}}(\Gamma_2^{\delta}))',\, H_{00}^{\frac{1}{2}}(\Gamma_2^{\delta})}.
	\end{equation*}
\end{itemize}
Combining these identities with the fact that $\mathcal{T}^{\delta}(w, v) \to \mathcal{T}(w, v)$ as $\delta \to 0^+$, we deduce Corollary \ref{05.11.C1} below.

\begin{corollary}\label{05.11.C1}
	For all $w \in H_{\Div}(\Omega)$ and $v \in H_\Ga^1(\Omega)$, the following limit holds:
	\begin{equation*}
		\llg \gamma_\nu(w), \gamma(v) \rrg_{(H_{00}^{\frac{1}{2}}(\Gamma_2^0))',\, H_{00}^{\frac{1}{2}}(\Gamma_2^0)} = \lim_{\delta \to 0^+} \llg \gamma_\nu^{\delta}(w), \gamma^{\delta}(v) \rrg_{(H_{00}^{\frac{1}{2}}(\Gamma_2^{\delta}))',\, H_{00}^{\frac{1}{2}}(\Gamma_2^{\delta})}.
	\end{equation*}
\end{corollary}

\begin{lemma}\label{02.01.L5}
	For every $w \in H_{\Div}(\Omega)$ and $u \in \mathcal{D}_\Ga(\overline{\Omega})$, the functions
	\begin{equation*}
		F(\delta) = \int_{\Gamma_2^{\delta}} |\gamma^{\delta} u|^2 \, \df x_1, \quad G(\delta) = \llg \gamma_\nu^{\delta}(w), \gamma^{\delta}(u) \rrg_{(H_{00}^{\frac{1}{2}}(\Gamma_2^{\delta}))',\, H_{00}^{\frac{1}{2}}(\Gamma_2^{\delta})}
	\end{equation*}
	are continuous on $[0, \frac{1}{4})$ (where $\gamma^0 := \gamma$ and $\gamma_\nu^0 := \gamma_\nu$ on $\Gamma_2^0$). In particular, both $F(\delta)$ and $G(\delta)$ are continuous at $\delta = 0$.
\end{lemma}

\begin{proof}
	Fix $u \in \mathcal{D}_\Ga(\overline{\Omega})$ and let $0 \leq \delta_1 < \delta_2 < \frac{1}{4}$. For the function $F(\delta)$, since $u \in C^\infty(\overline{\Omega})$, applying the fundamental theorem of calculus and Young's inequality gives
	\begin{equation*}
		\begin{split} 
			|F(\delta_1) - F(\delta_2)|
			&= \left|\int_{\Gamma_2^{\delta_1}} u^2 \, \df x_1 - \int_{\Gamma_2^{\delta_2}} u^2 \, \df x_1\right|
			= \left|\int_0^1 \int_{\delta_1}^{\delta_2} \frac{\partial (u^2)}{\partial x_2} \, \df x_2 \, \df x_1\right| \\
			&= 2 \left|\int_{(0,1) \times (\delta_1, \delta_2)} u \frac{\partial u}{\partial x_2} \, \df x\right|
			\leq \int_{(0,1) \times (\delta_1, \delta_2)} \left(u^2 + |\nabla u|^2\right) \df x.
		\end{split}
	\end{equation*}
	By the absolute continuity of the Lebesgue integral, the right-hand side tends to $0$ as $|\delta_2 - \delta_1| \to 0$, which proves that $F(\delta)$ is continuous on $[0, \frac{1}{4})$.
	
	Next, for any $w \in H_{\Div}(\Omega)$, applying Green's formula (Lemma \ref{01.31.L2} and Corollary \ref{05.11.C1}) on $\Omega_{\delta_1}$ and $\Omega_{\delta_2}$ (with $\Omega_0 := \Omega$), we directly obtain
	\begin{equation*}
		G(\delta_1) - G(\delta_2) = \mathcal{T}^{\delta_1}(w, u) - \mathcal{T}^{\delta_2}(w, u) = \int_{(0,1) \times (\delta_1, \delta_2)} \left[(\Div w) u + w \cdot \nabla u\right] \df x.
	\end{equation*}
	Applying the Cauchy-Schwarz inequality yields
	\begin{equation}\label{05.11.3} 
		|G(\delta_1) - G(\delta_2)| \leq \|w\|_{H_{\Div}((0,1) \times (\delta_1, \delta_2))} \|u\|_{H^1((0,1) \times (\delta_1, \delta_2))}.
	\end{equation}
	Again by the absolute continuity of the Lebesgue integral, the right-hand side of \eqref{05.11.3} vanishes as $|\delta_2 - \delta_1| \to 0$. Hence $G(\delta)$ is continuous on $[0, \frac{1}{4})$, and in particular at $\delta = 0$. This completes the proof.
\end{proof}

We now proceed to establish Green's formula for the weighted space $H_{\Div}(\Omega; A^{-1})$. To this end, we first introduce the bilinear form
\begin{equation*}
	\mathcal{T}_A: H_{\Div}(\Omega; A^{-1}) \times H_\Ga^1(\Omega; A) \to \mathbb{R}
\end{equation*}
defined by
\begin{equation*}
	\mathcal{T}_A(w,v) = \int_\Omega \left[(\Div w)v + w \cdot \nabla v\right] \df x, \mbox{ for all } (w,v) \in H_{\Div}(\Omega; A^{-1}) \times H_\Ga^1(\Omega; A).
\end{equation*}

\begin{lemma}[Green's formula]\label{02.01.L4}
	Let $\alpha \in [1,2)$. For any $w \in H_{\Div}(\Omega; A^{-1})$, there holds
	\begin{equation*}
		\mathcal{T}_A(w,v) = 0,  \text{ for all } v \in H_\Ga^1(\Omega; A).
	\end{equation*}
\end{lemma}

\begin{proof}
	First, for any $w \in H_{\Div}(\Omega; A^{-1})$ and $v \in H_\Ga^1(\Omega; A)$, applying the Cauchy-Schwarz inequality gives
	\begin{equation*}
		\begin{split} 
			|\mathcal{T}_A(w,v)|
			&= \left|\int_\Omega (\Div w) v \, \df x + \int_\Omega A^{-\frac{1}{2}}w \cdot A^{\frac{1}{2}}\nabla v \, \df x\right| \\
			&\leq \|\Div w\|_{L^2(\Omega)} \|v\|_{L^2(\Omega)} + \left(\int_\Omega A^{-1}w \cdot w \, \df x\right)^{\frac{1}{2}} \left(\int_\Omega A\nabla v \cdot \nabla v \, \df x\right)^{\frac{1}{2}} \\
			&\leq \|w\|_{H_{\Div}(\Omega; A^{-1})} \|v\|_{H^1(\Omega; A)},
		\end{split}
	\end{equation*}
	which implies that $\mathcal{T}_A$ is a bounded bilinear form on $H_{\Div}(\Omega; A^{-1}) \times H_\Ga^1(\Omega; A)$. Since $\mathcal{D}_\Ga(\overline{\Omega})$ is dense in $H_\Ga^1(\Omega; A)$, by continuity it suffices to prove that
	\begin{equation}\label{05.09.2}
		\mathcal{T}_A(w,v) = 0, \text{ for all } v \in \mathcal{D}_\Ga(\overline{\Omega}).
	\end{equation}
	
	Fix $w = (w_1, w_2) \in H_{\Div}(\Omega; A^{-1})$ and $v \in \mathcal{D}_\Ga(\overline{\Omega})$. Since $H_{\Div}(\Omega; A^{-1}) \hookrightarrow H_{\Div}(\Omega)$ and $\mathcal{D}_\Ga(\overline{\Omega}) \s  H_\Ga^1(\Omega)$, we have $\mathcal{T}_A(w,v) = \mathcal{T}(w,v)$, where $\mathcal{T}$ is the bilinear form defined in Lemma \ref{01.31.L2}. Recalling the function $G(\delta)$ from Lemma \ref{02.01.L5}, it follows from Lemma \ref{01.31.L2} and Lemma \ref{02.01.L5} that $\mathcal{T}(w,v) = G(0) = \lim_{\delta \to 0^+} G(\delta)$.
	
	To evaluate $G(\delta)$ for $\delta \in (0, \frac{1}{4})$, let $\{w_n\}_{n\in\mathbb{N}} \s  [C^\infty(\overline{\Omega})]^2$ be a sequence converging to $w$ in $H_{\Div}(\Omega)$ (guaranteed by Lemma \ref{01.30.L2}). By Lemma \ref{01.31.L1}, for every $\delta \in (0, \frac{1}{4})$,
	\begin{equation*}
		G(\delta) = \lim_{n\to\infty} \llg \gamma_\nu^\delta(w_n), \gamma^\delta(v) \rrg_{(H_{00}^{\frac{1}{2}}(\Gamma_2^\delta))',\, H_{00}^{\frac{1}{2}}(\Gamma_2^\delta)} = -\lim_{n\to\infty} \int_0^1 w_{n,2}(x_1, \delta) v(x_1, \delta) \, \df x_1.
	\end{equation*}
	Since $w_{n,2} \to w_2$ strongly in $L^2(\Omega)$, up to a subsequence we have $w_{n,2}(\cdot, \delta) \to w_2(\cdot, \delta)$ in $L^2(0,1)$ for almost every $\delta \in (0, \frac{1}{4})$. Consequently,
	\begin{equation*}
		G(\delta) = -\int_0^1 w_2(x_1, \delta) v(x_1, \delta) \, \df x_1, \text{ for a.e. } \delta \in \left(0, \frac{1}{4}\right).
	\end{equation*}
	Now, since $\alpha \in [1,2)$, for any $0 < \delta_1 < \delta_2 < \frac{1}{4}$, applying the Cauchy-Schwarz inequality on $(0,1)$ yields
	\begin{equation*}
		\begin{split}
			\int_{\delta_1}^{\delta_2} \frac{1}{\delta} |G(\delta)|^2 \, \df\delta
			&= \int_{\delta_1}^{\delta_2} \frac{1}{\delta} \left|\int_0^1 w_2(x_1, \delta) v(x_1, \delta) \, \df x_1\right|^2 \df\delta
			\leq \int_{\delta_1}^{\delta_2} \frac{1}{\delta} \int_0^1 |w_2(x_1, \delta) v(x_1, \delta)|^2 \, \df x_1 \, \df\delta \\
			&= \int_{(0,1) \times (\delta_1, \delta_2)} x_2^{-1} w_2^2 v^2 \, \df x
			\leq \|v\|_{L^\infty(\Omega)}^2 \int_{(0,1) \times (\delta_1, \delta_2)} x_2^{-\alpha} w_2^2 \, \df x \\
			&\leq \|v\|_{L^\infty(\Omega)}^2 \|w\|_{H_{\Div}(\Omega; A^{-1})}^2 < +\infty.
		\end{split}
	\end{equation*}
	If $G(0) \neq 0$, then by the continuity of $G$ at $\delta = 0$ (Lemma \ref{02.01.L5}), there would exist $\delta_2 \in (0, \frac{1}{4})$ such that $|G(\delta)| \geq \frac{1}{2}|G(0)| > 0$ for all $\delta \in (0, \delta_2)$, which would imply
	\begin{equation*}
		\int_{\delta_1}^{\delta_2} \frac{1}{\delta} |G(\delta)|^2 \, \df\delta \geq \frac{|G(0)|^2}{4} \log\left(\frac{\delta_2}{\delta_1}\right) \to +\infty  \text{ as } \delta_1 \to 0^+,
	\end{equation*}
	a contradiction. Therefore, $\mathcal{T}_A(w,v) = G(0) = 0$, which establishes \eqref{05.09.2} and completes the proof.
\end{proof}

\begin{lemma}\label{02.02.L1}
	The space $[C^\infty(\overline{\Omega})]^2 \cap H_{\Div}(\Omega; A^{-1})$ is dense in $H_{\Div}(\Omega; A^{-1})$.
\end{lemma}

\begin{proof}
	Note first that $[C_0^\infty(\Omega)]^2 \s  H_{\Div}(\Omega; A^{-1})$, whereas $[C^\infty(\overline{\Omega})]^2 \not\s  H_{\Div}(\Omega; A^{-1})$ for $\alpha \in [1,2)$ (for example, the constant vector field $u=(1,1) \in [C^\infty(\overline{\Omega})]^2$ does not belong to $H_{\Div}(\Omega; A^{-1})$).
	
	Suppose $w \in H_{\Div}(\Omega; A^{-1})$ is orthogonal to $[C^\infty(\overline{\Omega})]^2 \cap H_{\Div}(\Omega; A^{-1})$ in $H_{\Div}(\Omega; A^{-1})$, i.e.,
	\begin{equation*}
		\int_\Omega A^{-1}w \cdot v \, \df x+\int_\Omega(\Div w)(\Div v) \, \df x=0, \mbox{ for all } v \in [C^\infty(\overline{\Omega})]^2 \cap H_{\Div}(\Omega; A^{-1}).
	\end{equation*}
	Set $z = \Div w \in L^2(\Omega)$. Then,
	\begin{equation}\label{02.02.02}
		\int_\Omega z\Div v \, \df x = -\int_\Omega A^{-1}w\cdot v \, \df x, \mbox{ for all } v \in [C^\infty(\overline{\Omega})]^2 \cap H_{\Div}(\Omega; A^{-1}).
	\end{equation}
	Taking $v \in [C_0^\infty(\Omega)]^2$ in \eqref{02.02.02} shows that $\nabla z = A^{-1}w$ in the sense of distributions on $\Omega$. Hence $A\nabla z = w$, and
	\begin{equation*}
		\int_\Omega A\nabla z \cdot \nabla z \, \df x = \int_\Omega A^{-1}w \cdot w \, \df x < +\infty,
	\end{equation*}
	which implies $z \in \widehat{H}^1(\Omega; A) = H^1(\Omega; A)$ by Lemma \ref{01.28.L2} (or  \cite{GC,Heinonen}).
	
	Next, we determine the boundary trace of $z$ on $\partial\Omega - \Gamma_2^0$. Define the zero extensions to $\widetilde{\Omega}_1 := (-1,1) \times (0,1)$ by
	\begin{equation*}
		\widetilde{z}(x) =
		\begin{cases}
			z(x), & x \in \Omega,\\
			0, & x \in \widetilde{\Omega}_1 - \Omega,
		\end{cases}
		\qquad
		\widetilde{\nabla z}(x) =
		\begin{cases}
			A^{-1}(x)w(x), & x \in \Omega,\\
			0, & x \in \widetilde{\Omega}_1 - \Omega.
		\end{cases}
	\end{equation*}
	For every $\psi \in [C_0^\infty(\widetilde{\Omega}_1)]^2$, since $\supp \psi$ is a compact subset of $(-1,1) \times (0,1)$, $\psi$ vanishes in a neighborhood of $(-1,1) \times \{0\}$, and thus $\psi|_{\overline{\Omega}} \in [C^\infty(\overline{\Omega})]^2 \cap H_{\Div}(\Omega; A^{-1})$. Applying \eqref{02.02.02} gives
	\begin{equation*}
		\begin{split}
			\int_{\widetilde{\Omega}_1} \widetilde{\nabla z} \cdot \psi \, \df x
			&= \int_\Omega A^{-1}w \cdot \psi \, \df x = -\int_\Omega z \Div \psi \, \df x \\
			&= -\int_{\widetilde{\Omega}_1} \widetilde{z}\Div\psi \, \df x = \int_{\widetilde{\Omega}_1} \nabla \widetilde{z} \cdot \psi \, \df x.
		\end{split}
	\end{equation*}
	Thus $\nabla \widetilde{z} = \widetilde{\nabla z}$ in the sense of distributions on $\widetilde{\Omega}_1$, and hence $\widetilde{z} \in H^1(\widetilde{\Omega}_1; A)$. By Lemma \ref{01.30.L1} and the continuity of traces across the interior interface $\Gamma_1^0 = \{0\} \times (0,1)$ (noting that $\widetilde{z} \equiv 0$ on $(-1,0) \times (0,1)$), we obtain $Tz|_{\Gamma_1^0} = 0$.
	
	By the exact same zero-extension argument across $\Gamma_1^1 = \{1\} \times (0,1)$ and $\Gamma_2^1 = (0,1) \times \{1\}$, we deduce that $Tz = 0$ on $\partial\Omega - \Gamma_2^0$. Therefore, $z \in H_\Ga^1(\Omega; A)$ by Lemma \ref{01.29.L1}. Finally, for every $\widetilde{w} \in H_{\Div}(\Omega; A^{-1})$, applying Lemma \ref{02.01.L4} yields
	\begin{equation*}
		\begin{split}
			(w,\widetilde{w})_{H_{\Div}(\Omega; A^{-1})}
			&= \int_\Omega \left[A^{-1}w \cdot \widetilde{w} + (\Div w)(\Div \widetilde{w})\right] \df x \\
			&= \int_\Omega \left[\widetilde{w} \cdot \nabla z + (\Div \widetilde{w})z\right] \df x = \mathcal{T}_A(\widetilde{w}, z) = 0.
		\end{split}
	\end{equation*}
	Hence $w = 0$, which proves that $[C^\infty(\overline{\Omega})]^2 \cap H_{\Div}(\Omega; A^{-1})$ is dense in $H_{\Div}(\Omega; A^{-1})$. This completes the proof.
\end{proof}

\subsection{Green's formulas}\label{S2.3}

\begin{theorem}[Green's formula]\label{02.01.T6}
	Let $\alpha \in [1,2)$. The following statements are valid:
	
	(i) $H_{\Div}(\Om; A^{-1}) \subseteq \ker \ga_\nu = \left\{w\in H_{\Div}(\Om)\colon \ga_\nu(w) = 0\right\}$.
		
	(ii) For every $u\in H^2(\Om; A)$, there holds 
	\begin{equation*}
		\f{\pt u}{\pt\nu_A} := \ga_\nu(A\nabla u) = 0 \mbox{ in } \big(H_{00}^{\frac{1}{2}}(\Gamma_2^0)\big)'. 
	\end{equation*}
	Furthermore, for all $(u,v)\in H^2(\Om; A)\times H_\Ga^1(\Om; A)$, the following Green's formula holds:
		\begin{equation*}
			\int_\Om A\nabla u\cdot \nabla v\,\df x = -\int_\Om \left[\Div(A\nabla u)\right]v\,\df x.
		\end{equation*} 
\end{theorem}

\begin{proof}
	{\rm (i)} Let $w\in [C^\iy(\ol\Om)]^2 \cap H_{\Div}(\Om; A^{-1})$. For any $\psi\in \mcD_\Ga(\ol \Om)$, recall the function
	\begin{equation*}
		G(\de) = \llg \ga_\nu^\de(w), \ga^\de(\psi)\rrg_{(H_{00}^{\f{1}{2}}(\Ga_2^\de))',\, H_{00}^\f{1}{2}(\Ga_2^\de)}, \mbox{ for } \de \in \left[0, \f{1}{4}\right).
	\end{equation*}
	By Lemmas \ref{01.31.L2}, \ref{02.01.L5}, and \ref{02.01.L4}, $G(\de)$ is continuous on $[0,\f{1}{4})$ and satisfies
	\begin{equation*}
		\llg \ga_\nu(w), \ga(\psi)\rrg_{(H_{00}^{\f{1}{2}}(\Ga_2^0))',\, H_{00}^\f{1}{2}(\Ga_2^0)} = G(0) = \mathcal{T}(w, \psi) = \mathcal{T}_A(w, \psi) = 0.
	\end{equation*}
	Since $\ga(\mcD_\Ga(\ol\Om)) = C_0^\iy(\Ga_2^0)$ is dense in $H_{00}^{\frac{1}{2}}(\Ga_2^0)$ by Remark \ref{02.01.R1}, it follows that $\ga_\nu(w) = 0$ in $(H_{00}^{\frac{1}{2}}(\Ga_2^0))'$. Furthermore, by Lemma \ref{01.31.L1} and the continuous embedding $H_{\Div}(\Om; A^{-1}) \hookrightarrow H_{\Div}(\Om)$, we have
	\begin{equation*}
		\|\ga_\nu(w)\|_{(H_{00}^{\f{1}{2}}(\Ga_2^0))'} \leq \|w\|_{H_{\Div}(\Om)} \leq \|w\|_{H_{\Div}(\Om; A^{-1})}, \text{ for all } w \in H_{\Div}(\Om; A^{-1}),
	\end{equation*}
	which shows that $\ga_\nu: H_{\Div}(\Om; A^{-1}) \to (H_{00}^{\f{1}{2}}(\Ga_2^0))'$ is a bounded linear operator. Since $[C^\iy(\ol\Om)]^2 \cap H_{\Div}(\Om; A^{-1})$ is dense in $H_{\Div}(\Om; A^{-1})$ by Lemma \ref{02.02.L1}, we conclude that $\ga_\nu(w) = 0$ for all $w \in H_{\Div}(\Om; A^{-1})$. This proves {\rm (i)}.
	
	{\rm (ii)} Let $u\in H^2(\Om; A)$ and set $w = A\nabla u$. Since $u \in H_\Ga^1(\Om; A)$ and $\Div(A\nabla u) \in L^2(\Om)$, we have $w \in [L^2(\Om)]^2$, $\Div w = \Div(A\nabla u) \in L^2(\Om)$, and
	\begin{equation*}
		A^{-1}w \cdot w = A^{-1}(A\nabla u) \cdot (A\nabla u) = A\nabla u \cdot \nabla u \in L^1(\Om),
	\end{equation*}
	so that $A\nabla u \in H_{\Div}(\Om; A^{-1})$. By part {\rm (i)}, we immediately obtain $\f{\pt u}{\pt \nu_A} = \ga_\nu(A\nabla u) = 0$ in $(H_{00}^{\frac{1}{2}}(\Ga_2^0))'$. Finally, for any $v \in H_\Ga^1(\Om; A)$, applying Lemma \ref{02.01.L4} with $w = A\nabla u$ yields
	\begin{equation*}
		0 = \mathcal{T}_A(A\nabla u, v) = \int_\Om \left[\Div(A\nabla u) v + A\nabla u \cdot \nabla v\right] \df x,
	\end{equation*}
	which rearranges to the desired identity. This completes the proof.
\end{proof}

\begin{remark}
	In light of Theorem \ref{02.01.T6}, for any $u \in H^2(\Om; A)$, the homogeneous Neumann boundary condition $\f{\pt u}{\pt \nu_A} = 0$ on $\Ga_2^0$ in \eqref{01.27.1} is well-defined in the sense of normal traces and is naturally satisfied without imposing additional boundary constraints on $H^2(\Om; A)$.
\end{remark}

\subsection{Spectrum of $\mcA$}\label{S2.4}

Denote the domain of the operator $\mcA$ by
\begin{equation}\label{11.14.4}
	D(\mcA)=H^2(\Om;A). 
\end{equation}

Consider the stationary degenerate elliptic boundary value problem
\begin{equation}\label{11.14.2}
	\begin{cases}
		\mcA u=g, &\mbox{in }\Om,\\
		u=0, &\mbox{on }\Ga,\\
		\f{\pt u}{\pt\nu_A}=0, &\mbox{on } \Ga_2^0, 
	\end{cases}
\end{equation}
where $g\in L^2(\Om)$. We say that $u\in H_\Ga^1(\Om;A)$ is a weak solution to \eqref{11.14.2} if  
\begin{equation}\label{11.14.3}
	\int_\Om \nabla u\cdot A\nabla v\,\df x=\int_\Om gv\,\df x
\end{equation}
for all $v\in H_\Ga^1(\Om;A)$. Note that the variational formulation \eqref{11.14.3} is motivated by the Green's formula established in Theorem \ref{02.01.T6}\,{\rm (ii)}, under which the boundary integral on $\Ga_2^0$ vanishes naturally for $u \in D(\mcA)$.

\begin{lemma}\label{11.14.L1}
	For every $g\in L^2(\Om)$, there exists a unique weak solution $u\in D(\mcA)$ to \eqref{11.14.2}. Moreover, 
	\begin{equation}\label{11.14.6}
		\|u\|_{H^2(\Om;A)}+\|u\|_{H_\Ga^1(\Om;A)}\leq C\|g\|_{L^2(\Om)},
	\end{equation}
	where the positive constant $C$ depends only on $\al$. 
\end{lemma}

\begin{proof}
	Consider the symmetric bilinear form
	\begin{equation}\label{11.14.5}
		a(u,v)=\int_\Om\nabla u\cdot A\nabla v\,\df x = (u,v)_{H_\Ga^1(\Om;A)}, \mbox{ for all } u,v\in H_\Ga^1(\Om;A).
	\end{equation}
	Clearly, $a(\cdot,\cdot)$ is continuous and coercive on $H_\Ga^1(\Om;A)$ with $a(u,u) = \|u\|_{H_\Ga^1(\Om;A)}^2$. By the Lax-Milgram theorem, for every $g\in L^2(\Om)$, there exists a unique weak solution $u\in H_\Ga^1(\Om;A)$ satisfying \eqref{11.14.3}. Taking $v=u$ in \eqref{11.14.3} and using the weighted Poincar\'e inequality \eqref{11.14.7} in Remark \ref{11.14.R1}, we obtain
	\begin{equation*}
		\|u\|_{H_\Ga^1(\Om;A)}^2 = a(u,u) = \int_\Om gu\,\df x \leq \|g\|_{L^2(\Om)}\|u\|_{L^2(\Om)} \leq C\|g\|_{L^2(\Om)}\|u\|_{H_\Ga^1(\Om;A)},
	\end{equation*}
	and thus $\|u\|_{H_\Ga^1(\Om;A)}\leq C\|g\|_{L^2(\Om)}$.
	
	Finally, testing \eqref{11.14.3} with arbitrary $v\in C_0^\iy(\Om)\s  H_\Ga^1(\Om;A)$, we deduce that $-\Div(A\nabla u) = g$ in the sense of distributions on $\Om$. Since $g\in L^2(\Om)$, it follows that $\Div(A\nabla u) = -g \in L^2(\Om)$, and hence $u\in H^2(\Om;A) = D(\mcA)$. Using \eqref{11.14.7} again, we have $\|u\|_{H^1(\Om;A)}^2 = \|u\|_{H_\Ga^1(\Om;A)}^2 + \|u\|_{L^2(\Om)}^2 \leq (1+C^2)\|u\|_{H_\Ga^1(\Om;A)}^2$, which yields
	\begin{equation*}
		\|u\|_{H^2(\Om;A)}^2 = \|u\|_{H^1(\Om;A)}^2 + \|\Div(A\nabla u)\|_{L^2(\Om)}^2 \leq C\|g\|_{L^2(\Om)}^2.
	\end{equation*}
	Combining these estimates gives \eqref{11.14.6}. This completes the proof.
\end{proof}

By Lemmas \ref{05.09.L1} and \ref{11.14.L1} and Theorem \ref{02.01.T6}, the operator 
\begin{equation*}
	\mathcal{A}: D(\mcA)\s L^2(\Om)\to L^2(\Omega)
\end{equation*}
is a positive self-adjoint operator with compact resolvent, and therefore admits a discrete spectrum consisting of positive eigenvalues (counted according to their multiplicities)
\begin{equation*}
	0<\lambda_1\leq \lambda_2\leq \cdots \leq \lambda_n\leq \cdots, \quad \la_n \to +\infty  \text{ as } n\to\infty.
\end{equation*}
Moreover, from the weighted Poincar\'e inequality \eqref{11.14.7}, we obtain 
\begin{equation*}
	\la_1\geq C_P^{-1}, 
\end{equation*}
where $C_P = C_P(\al) > 0$ denotes the Poincar\'e constant in \eqref{11.14.7}. Let $\Phi_n \in D(\mcA)$ be a normalized eigenfunction corresponding to $\la_n$ (i.e., $\mcA\Phi_n = \la_n\Phi_n$ and $\|\Phi_n\|_{L^2(\Om)} = 1$). Then, $\{\Phi_n\}_{n\in\N^*}$ forms an orthonormal basis of $L^2(\Om)$, and $\{\la_n^{-\f{1}{2}}\Phi_n\}_{n\in\N^*}$ forms an orthonormal basis of $H_\Ga^1(\Om;A)$.

\subsection{Weak solution}\label{S2.5}

We consider the degenerate parabolic initial-boundary value problem
\begin{equation}\label{11.14.8}
	\begin{cases}
		\partial_t \varphi - \Div(A\nabla \varphi) = f, & \text{in } Q, \\
		\varphi = 0, & \text{on } \Ga \times (0,T), \\
		\frac{\partial \varphi}{\partial \nu_A} = 0, & \text{on } \Ga_2^0 \times (0,T), \\
		\varphi(0) = \varphi^0, & \text{in } \Omega,
	\end{cases}
\end{equation}
where $f\in L^2(Q)$ and $\vp^0\in L^2(\Om)$. 

Since $\mcA = -\Div(A\nabla \cdot): D(\mcA)\to L^2(\Omega)$ is a positive self-adjoint operator, its negative $-\mathcal{A}$ is self-adjoint and $m$-dissipative on $L^2(\Omega)$. Consequently, by the Lumer--Phillips theorem (see, e.g., \cite[Theorem~3.8.4]{Weiss}), $-\mathcal{A}$ generates an analytic $C_0$-semigroup of contractions $\{S(t)\}_{t\geq 0}$ on $L^2(\Omega)$. Therefore, for every $\vp^0\in L^2(\Om)$ and $f\in L^2(Q)$, problem \eqref{11.14.8} admits a unique weak (mild) solution
\begin{equation*}
	\varphi \in C([0,T]; L^2(\Omega)) \cap L^2(0,T; H_\Ga^1(\Omega; A)) \cap H^1(0,T; H_\Ga^{-1}(\Omega; A)),
\end{equation*}
which satisfies the standard energy estimate
\begin{equation}\label{05.09.4}
	\sup_{t\in [0,T]}\|\varphi(t)\|_{L^2(\Omega)}^2 + \int_0^T\|\varphi(t)\|_{H_\Ga^1(\Omega; A)}^2\, \df t \leq C\left(\|\varphi^0\|_{L^2(\Omega)}^2 + \int_0^T \|f(t)\|_{L^2(\Omega)}^2\, \df t\right),
\end{equation}
where $C = C(\alpha) > 0$ is a constant independent of $T$, $\vp^0$, and $f$. Moreover, if $\vp^0 \in H_\Ga^1(\Om;A)$, then $\varphi$ enjoys the higher regularity $\varphi \in C([0,T]; H_\Ga^1(\Omega; A)) \cap L^2(0,T; H^2(\Omega; A)) \cap H^1(0,T; L^2(\Omega))$.

Furthermore, in terms of the spectral decomposition of $\mcA$, the unique weak solution to \eqref{11.14.8} is explicitly represented by
\begin{equation}\label{11.14.9}
	\begin{split} 
	\vp(t) 
	&= S(t)\vp^0 + \int_0^t S(t-s)f(s)\,\df s \\
	&= \sum_{n\in\N^*} \left[e^{-\la_n t}(\vp^0,\Phi_n)_{L^2(\Om)} + \int_0^t e^{-\la_n(t-s)}(f(s),\Phi_n)_{L^2(\Om)}\,\df s\right]\Phi_n
	\end{split} 
\end{equation}
for all $t\in [0,T]$.

\section{Method of separation of variables}\label{S3}

Let $\mcA$ be defined as in \eqref{11.14.1}. Denote the one-dimensional differential operators
\begin{equation*}
	\mcA^{(1)}u = -\pt_{x_1x_1}u, \qquad \mcA^{(2)}u = -\pt_{x_2}\left(x_2^\al \pt_{x_2}u\right).
\end{equation*}
Then, $\mcA$ admits the additive decomposition $\mcA = \mcA^{(1)} + \mcA^{(2)}$. By a slight abuse of notation, we regard $\mcA^{(1)}$ and $\mcA^{(2)}$ as acting on both functions of two variables $(x_1, x_2) \in \Om$ and functions of a single variable ($x_1 \in (0,1)$ or $x_2 \in (0,1)$, respectively).

\subsection{One-dimensional cases}\label{S3.1}

We define the one-dimensional weighted Sobolev space on $\La=(0,1)$ by
\begin{equation*}
	H^1(\La; \al)=\left\{u\in L^2(\La)\colon \int_\La x_2^\al |\pt_{x_2}u|^2\,\df x_2<+\iy\right\},
\end{equation*}
equipped with the inner product and norm
\begin{equation*}
	(u,v)_{H^1(\La;\al)}=\int_\La x_2^\al (\pt_{x_2}u)(\pt_{x_2}v)\,\df x_2 + \int_\La uv\,\df x_2,\quad \|u\|_{H^1(\La;\al)}=(u,u)_{H^1(\La;\al)}^{\f{1}{2}}. 
\end{equation*}
Set
\begin{equation*}
	H_0^1(\La;\al)=\{u\in H^1(\La;\al)\colon u(1)=0\},
\end{equation*}
where the Dirichlet boundary condition $u(1)=0$ is well-defined since $x_2^\al$ is non-degenerate near $x_2=1$. Furthermore, we define
\begin{equation*}
	H^2(\La;\al)=\left\{u\in H^1(\La;\al)\colon \mcA^{(2)}u\in L^2(\La)\right\}, 
\end{equation*}
and set the domain of $\mcA^{(2)}$ as
\begin{equation*}
	D(\mcA^{(2)})=H_0^1(\La;\al)\cap H^2(\La;\al). 
\end{equation*}

Analogous to Lemma \ref{01.28.L3} in the two-dimensional case, we have the following one-dimensional Hardy-type inequalities.

\begin{lemma}[{\cite[Proposition 2.1, p.~164]{Alabau}}]\label{11.14.L2}
	Let $u\in H_0^1(\La;\al)$.
	
	(i) If $\al\in (1,2)$, then
		\begin{equation*}
			\int_\La x_2^{\al-2}u^2\,\df x_2\leq \f{4}{(\al-1)^2}\int_\La x_2^\al |\pt_{x_2}u|^2\,\df x_2. 
		\end{equation*}
		
		(ii) If $\al=1$, then
		\begin{equation*}
			\int_\La u^2\,\df x_2 \leq 4\int_\La x_2|\pt_{x_2}u|^2\,\df x_2.
		\end{equation*}
		Moreover, for any $\beta>0$, there exists a constant $C(\beta)>0$ depending only on $\beta$ such that
		\begin{equation*}
			\int_\La x_2^{-1+\beta}u^2\,\df x_2 \leq C(\beta)\int_\La x_2|\pt_{x_2}u|^2\,\df x_2.
		\end{equation*} 
\end{lemma}

\begin{proof}
	The proof is completely analogous to that of Lemma \ref{01.28.L3} (indeed, it corresponds to the one-dimensional case independent of $x_1$).
\end{proof}

\begin{remark}\label{11.14.R2}
	From Lemma \ref{11.14.L2}, we obtain 
	\begin{equation}\label{11.14.10}
		\int_\La u^2\,\df x_2\leq C_P\int_\La x_2^\al |\pt_{x_2}u|^2\,\df x_2, \mbox{ for all } u\in H_0^1(\La;\al), 
	\end{equation}
	which is the  Poincar\'e inequality in $H_0^1(\La;\al)$. Hereafter, we equip $H_0^1(\La;\al)$ with the equivalent inner product and norm
	\begin{equation*}
		(u,v)_{H_0^1(\La;\al)}=\int_\La x_2^\al (\pt_{x_2}u)(\pt_{x_2}v)\,\df x_2,\quad \|u\|_{H_0^1(\La;\al)}=\left(\int_\La x_2^\al |\pt_{x_2}u|^2\,\df x_2\right)^{\f{1}{2}}. 
	\end{equation*}
\end{remark}

\begin{lemma}\label{11.14.L3}
	The embedding $H_0^1(\La;\al)\hra L^2(\La)$ is compact. 
\end{lemma}

\begin{proof}
	The proof is completely the same as that of Lemma \ref{05.09.L1}. 
\end{proof}

\begin{proposition}\label{prop:oned-realization}
For $\al\in[1,2)$, the form $a(u,v)=\int_0^1 x^\al u'v'\,\df x$ on $V=H_0^1(\La;\al)$ induces the positive self-adjoint operator $\mcA^{(2)}$ with compact resolvent. Every $u\in D(\mcA^{(2)})$ satisfies $\lim_{x\to0^+}x^\al u'(x)=0$.
\end{proposition}

\begin{proof}
The symmetric form $a$ is densely defined since $C_0^\infty(\La)\subset V$. By \eqref{11.14.10}, its energy norm is equivalent to the Hilbert norm on $V$, so $a$ is closed and coercive. The representation theorem for closed symmetric forms gives a positive self-adjoint operator $A_F$. For $u\in D(A_F)$, testing $a(u,v)=(A_Fu,v)_{L^2(\La)}$ against $v\in C_0^\infty(\La)$ gives $-(x^\al u')'=A_Fu$ in distributions.

Conversely, suppose $u\in V$ and $q=x^\al u'$ has distributional derivative in $L^2(\La)$. Since $\int_0^1 x^{-\al}q^2\,\df x<\infty$, we have $q\in H^1(\La)$, and continuity forces $q(0)=0$ because $x^{-\al}$ is not integrable at zero. For $v\in V$, integrate by parts on $(r,1)$. The endpoint term at $1$ vanishes, and Cauchy--Schwarz gives
\begin{equation*}
 |q(r)v(r)|\leq \|q'\|_{L^2(\La)}\,a(v,v)^{1/2}
 \left(r\int_r^1 x^{-\al}\,\df x\right)^{1/2}\longrightarrow 0
 \qquad(r\to0^+),
\end{equation*}
since $\al<2$. Thus $a(u,v)=(-q',v)_{L^2(\La)}$ for every $v\in V$. This identifies $D(A_F)=V\cap H^2(\La;\al)$ and $A_F=\mcA^{(2)}$. Finally, the form estimate bounds $(I+A_F)^{-1}$ from $L^2(\La)$ into $V$, whose embedding into $L^2(\La)$ is compact by Lemma~\ref{11.14.L3}.
\end{proof}

Consequently, $\mcA^{(2)}$ admits a discrete spectrum consisting of positive eigenvalues
\begin{equation*}
	0<\la_1^{(2)}\leq \la_2^{(2)}\leq \cdots\leq \la_n^{(2)}\leq \cdots, \quad \la_n^{(2)}\ra +\iy \mbox{ as } n\ra\iy.
\end{equation*}
Moreover, from \eqref{11.14.10}, we have 
\begin{equation*}
	\la_1^{(2)}\geq C_P^{-1}. 
\end{equation*}
Let $\psi_n\in D(\mcA^{(2)})$ be a normalized eigenfunction corresponding to $\la_n^{(2)}$ (i.e., $\mcA^{(2)}\psi_n = \la_n^{(2)}\psi_n$ and $\|\psi_n\|_{L^2(\La)} = 1$). Then, $\{\psi_n\}_{n\in\N^*}$ forms an orthonormal basis of $L^2(\La)$, and $\{(\la_n^{(2)})^{-\f{1}{2}}\psi_n\}_{n\in\N^*}$ forms an orthonormal basis of $H_0^1(\La;\al)$.

\subsection{Method of separation of variables}\label{S3.2}

Denote the normalized eigenfunctions of the one-dimensional Dirichlet Laplacian $\mcA^{(1)} = -\pt_{x_1x_1}$ on $\La=(0,1)$ by
\begin{equation*}
	e_m(x_1)=\sqrt{2}\sin (m\pi x_1), \mbox{ for } m\in\N^*,
\end{equation*}
corresponding to the eigenvalues $\la_m^{(1)} = m^2\pi^2$, and define the tensor-product family
\begin{equation*}
	\mcE=\{e_m(x_1)\psi_n(x_2)\}_{m,n\in\N^*}. 
\end{equation*}
Then we have the following completeness result.

\begin{lemma}\label{11.14.L4}
	The space $H_\Ga^1(\Om;A)$ coincides with the closure of $\Span\,\mcE$ in $H_\Ga^1(\Om;A)$, i.e.,
	\begin{equation*}
		H_\Ga^1(\Om;A) = \ol{\Span\,\mcE}^{\|\cdot\|_{H_\Ga^1(\Om;A)}}. 
	\end{equation*}
\end{lemma}

\begin{proof}
	For each $m,n \in \N^*$, let $\Phi_{mn}(x_1,x_2) := e_m(x_1)\psi_n(x_2)$. Since $e_m \in C^\iy([0,1])$ with $e_m(0)=e_m(1)=0$ and $\psi_n \in D(\mcA^{(2)})$, it is straightforward to verify that $\Phi_{mn} \in D(\mcA) \s  H_\Ga^1(\Om;A)$ and
	\begin{equation*}
		\mcA \Phi_{mn} = \left(\mcA^{(1)}e_m\right)\psi_n + e_m\left(\mcA^{(2)}\psi_n\right) = \left(\la_m^{(1)} + \la_n^{(2)}\right)\Phi_{mn}.
	\end{equation*}
	Because $H_\Ga^1(\Om;A)$ is a closed Hilbert space, it follows that $\ol{\Span\,\mcE}^{\|\cdot\|_{H_\Ga^1(\Om;A)}} \s H_\Ga^1(\Om;A)$.
	
	To prove the reverse inclusion, since $H_\Ga^1(\Om;A)$ is a Hilbert space equipped with the inner product $(u,v)_{H_\Ga^1(\Om;A)} = \int_\Om \nabla u\cdot A\nabla v\,\df x$, it suffices to show that if $u \in H_\Ga^1(\Om;A)$ satisfies
	\begin{equation}\label{11.14.11}
		(u, \Phi_{mn})_{H_\Ga^1(\Om;A)} = 0, \mbox{ for all } m,n\in\N^*,
	\end{equation}
	then $u = 0$. 
	
	Indeed, since $\Phi_{mn} \in D(\mcA) = H^2(\Om;A)$, applying the Green's formula in Theorem \ref{02.01.T6}\,{\rm (ii)} to \eqref{11.14.11} gives
	\begin{equation*}
		0 = \int_\Om \nabla u\cdot A\nabla \Phi_{mn}\,\df x = \int_\Om u \left(\mcA \Phi_{mn}\right) \df x = \left(\la_m^{(1)} + \la_n^{(2)}\right) \int_\Om u(x_1,x_2) e_m(x_1)\psi_n(x_2)\,\df x.
	\end{equation*}
	Since $\la_m^{(1)} + \la_n^{(2)} > 0$ for all $m,n\in\N^*$, Fubini's theorem yields
	\begin{equation*}
		\int_0^1 \left(\int_0^1 u(x_1,x_2) e_m(x_1)\,\df x_1\right) \psi_n(x_2)\,\df x_2 = 0, \mbox{ for all } m,n\in\N^*.
	\end{equation*}
	For each fixed $m\in\N^*$, since $x_2 \mapsto \int_0^1 u(x_1,x_2)e_m(x_1)\,\df x_1$ belongs to $L^2(\La)$ and $\{\psi_n\}_{n\in\N^*}$ is an orthonormal basis of $L^2(\La)$, we deduce that
	\begin{equation*}
		\int_0^1 u(x_1,x_2) e_m(x_1)\,\df x_1 = 0, \mbox{ for a.e. } x_2\in (0,1).
	\end{equation*}
	Taking the union over all $m\in\N^*$ of the corresponding null sets in $(0,1)$, we find that for almost every $x_2\in (0,1)$, the identity $\int_0^1 u(x_1,x_2)e_m(x_1)\,\df x_1 = 0$ holds simultaneously for all $m\in\N^*$. Because $\{e_m\}_{m\in\N^*}$ is an orthonormal basis of $L^2(0,1)$, this implies $u(x_1,x_2) = 0$ for a.e. $x_1\in (0,1)$ and a.e. $x_2\in (0,1)$, i.e., $u = 0$ in $H_\Ga^1(\Om;A)$. This completes the proof.
\end{proof}

\begin{remark}\label{11.14.R3}
	Since $H_\Ga^1(\Om;A)$ is continuously and densely embedded into $L^2(\Om)$ (as $\mcD_\Ga(\ol\Om) \s H_\Ga^1(\Om;A)$ and $C_0^\iy(\Om) \s \mcD_\Ga(\ol\Om)$ is dense in $L^2(\Om)$), it follows immediately from Lemma \ref{11.14.L4} that $\Span\,\mcE$ is also dense in $L^2(\Om)$, i.e.,
	\begin{equation*}
		L^2(\Om) = \ol{\Span\,\mcE}^{\|\cdot\|_{L^2(\Om)}}.
	\end{equation*}
	Consequently, $\mcE = \{e_m(x_1)\psi_n(x_2)\}_{m,n\in\N^*}$ forms a complete orthonormal basis of $L^2(\Om)$, and the eigenvalues of $\mcA$ are given precisely by $\{\la_m^{(1)} + \la_n^{(2)}\}_{m,n\in\N^*}$ (counted according to multiplicities).
\end{remark}

Now, let $\vp$ be the weak solution to \eqref{11.14.8}. Expanding $\vp$ with respect to the orthonormal basis $\{e_m\}_{m\in\N^*}$ in the $x_1$-variable as
\begin{equation}\label{11.14.17}
	\vp(x_1,x_2,t)=\sum_{m\in \N^*} \vp_m(x_2,t)e_m(x_1), 
\end{equation}
each Fourier mode $\vp_m(x_2,t) := (\vp(\cdot,x_2,t), e_m)_{L^2(\La)}$ ($m\in\N^*$) is a weak solution to the one-dimensional degenerate parabolic problem
\begin{equation}\label{11.14.12}
	\begin{cases}
		\pt_t\vp_m+\mcA^{(2)}\vp_m+\la_m^{(1)}\vp_m=f_m, &\mbox{in }\La_T:=\La\ts (0,T),\\
		\vp_m(1,t)=0, &\mbox{for }t\in (0,T), \\
		\lim_{x_2\to 0^+} x_2^\al \pt_{x_2}\vp_m(x_2,t)=0, &\mbox{for }t\in (0,T), \\
		\vp_m(x_2,0)=\vp_{m}^0(x_2), &\mbox{in }\La, 
	\end{cases}
\end{equation}
where 
\begin{equation*}
	f_m(x_2,t)=(f(\cdot,x_2,t),e_m)_{L^2(\La)}, \quad \vp_{m}^0(x_2)=(\vp^0(\cdot,x_2),e_m)_{L^2(\La)}, \mbox{ for all }m\in\N^*. 
\end{equation*}

\begin{remark}\label{11.14.R4}
	Analogous to Section \ref{S2.5}, for each $m\in\N^*$, the existence and uniqueness of the weak solution $\vp_m \in C([0,T];L^2(\La)) \cap L^2(0,T;H_0^1(\La;\al))$ to \eqref{11.14.12} can be readily established via the spectral decomposition of $\mcA^{(2)}$ (or the Lumer-Phillips theorem).
\end{remark}

\section{Carleman estimate and observability}\label{S4}

In this section, we shall establish a global Carleman estimate for the one-dimensional degenerate parabolic equation \eqref{11.14.12}. Note that the spatial differential operator $\mcA^{(2)}$ is of degenerate Sturm-Liouville type, and the weighted boundary condition at $x_2 = 0$ ensures that all integrations by parts in the subsequent derivation are rigorously justified.

For any $s > 0$, denote the Carleman weight functions
\begin{equation}\label{11.14.13}
	\Theta(t)=\f{1}{[t(T-t)]^4},\quad \eta(x_2)=x_2^{2-\al}, \quad \xi(x_2,t)=\Theta(t)(2-\eta(x_2)), 
\end{equation}
and set the transformed variable
\begin{equation}\label{11.14.14}
	z = \vp_m e^{-s\xi} \iff \vp_m = z e^{s\xi}. 
\end{equation}
Since $\xi(x_2,t) \to +\iy$ as $t \to 0^+$ or $t \to T^-$, and $e^{-s\xi}$ preserves the spatial boundary conditions of $\vp_m$, it is easily verified (by a standard density argument for smooth solutions) that $z$ satisfies
\begin{equation}\label{11.14.15}
	\begin{split}
		&{\rm (i)}\ z(\cdot,t) = \pt_{x_2}z(\cdot,t) = 0, \mbox{ for } t=0,T, \\ 
		&{\rm (ii)}\ z(1,t) = 0  \mbox{ and }  \lim_{x_2\to 0^+} x_2^\al \pt_{x_2}z(x_2,t) = 0,  \mbox{ for } t\in (0,T). 
	\end{split}
\end{equation}
Substituting \eqref{11.14.14} into \eqref{11.14.12}, we obtain 
\begin{equation*}
	e^{-s\xi}f_m = P_1 z + P_2 z + K z, 
\end{equation*}
where 
\begin{equation*}
	\begin{split}
		P_1 z &= z_t - 2sx_2^\al (\pt_{x_2}z)(\pt_{x_2}\xi) - sz\pt_{x_2}(x_2^\al \pt_{x_2}\xi),\\
		P_2 z &= -\pt_{x_2}(x_2^\al\pt_{x_2}z) + sz\xi_t - s^2zx_2^\al (\pt_{x_2}\xi)^2,\\
		K z &= \la_m^{(1)}z. 
	\end{split}
\end{equation*}

\subsection{Computation and estimates}\label{S4.1}

(1) From \eqref{11.14.15}, we obtain 
\begin{equation*}
	\begin{split}
		(P_1z,P_2z)_{L^2(\La_T)}
		&=s\int_0^T \left. x_2^{2\al}(\pt_{x_2}z)^2(\pt_{x_2}\xi)\right|_{x_2=0}^{x_2=1}\df t\\
		&\hspace{4.5mm}-s^2\int_0^T \left.z^2\xi_t x_2^\al \pt_{x_2}\xi\right|_{x_2=0}^{x_2=1}\df t+s^3\int_0^T \left.z^2x_2^{2\al} (\pt_{x_2}\xi)^3\right|_{x_2=0}^{x_2=1}\df t\\
		&\hspace{4.5mm}-\f{s}{2}\iint_{\La_T}z^2\xi_{tt}\df x_2\df t+2s^2\iint_{\La_T} z^2x_2^\al (\pt_{x_2}\xi)(\pt_{x_2}\xi_t)\df x_2\df t\\
		&\hspace{4.5mm}-s\iint_{\La_T} zx_2^\al (\pt_{x_2}z)\pt_{x_2x_2} (x_2^\al \pt_{x_2}\xi)\df x_2\df t\\
		&\hspace{4.5mm}+\al s\iint_{\La_T} x_2^{2\al-1}(\pt_{x_2}z)^2\pt_{x_2}\xi\df x_2\df t-2s\iint_{\La_T}x_2^\al (\pt_{x_2}z)^2\pt_{x_2}(x_2^\al \pt_{x_2}\xi)\df x_2\df t\\
		&\hspace{4.5mm}-s^3\iint_{\La_T} z^2x_2^\al (\pt_{x_2}\xi)\pt_{x_2}\left[x_2^\al (\pt_{x_2}\xi)^2\right]\df x_2\df t. 
	\end{split}
\end{equation*}

(2) From \eqref{11.14.15}, we obtain 
\begin{equation*}
	(P_1z,Kz)_{L^2(\La_T)}=-s\la_m^{(1)}\int_0^T \left.z^2x_2^\al \pt_{x_2}\xi \right|_{x_2=0}^{x_2=1}\df t. 
\end{equation*}

{\rm (3)} By direct computation from \eqref{11.14.13}, we have
\begin{equation*} 
	|\Theta'|\leq 4T\Theta^{\f{5}{4}}, \quad |\Theta''|\leq 20T^2\Theta^{\f{3}{2}}, \quad \xi_t=\Theta'(2-\eta),\quad \xi_{tt} =\Theta''(2-\eta), 
\end{equation*}
together with
\begin{equation*}
	\pt_{x_2}\xi=-(2-\al)\Theta x_2^{1-\al},\quad  \pt_{x_2}\xi_t=-(2-\al)\Theta' x_2^{1-\al}, \quad x_2^\al \pt_{x_2}\xi=-(2-\al)\Theta x_2,
\end{equation*}
and 
\begin{equation*}
	\pt_{x_2}(x_2^\al \pt_{x_2}\xi)=-(2-\al)\Theta, \quad \pt_{x_2x_2}(x_2^\al \pt_{x_2}\xi)=0,\quad  \pt_{x_2}\left[x_2^\al (\pt_{x_2}\xi)^2\right]=(2-\al)^3\Theta^2 x_2^{1-\al}. 
\end{equation*}

Notice that for a.e. $t\in (0,T)$, since $z(\cdot,t)\in H_0^1(\La;\al)$ and $x_2^2 \leq x_2^\al$ on $\La$, we have $x_2 z^2(\cdot,t) \in W^{1,1}(\La)$ (as $\int_0^1 |\pt_{x_2}(x_2 z^2)|\,\df x_2 \leq \int_0^1 (2z^2 + x_2^\al |\pt_{x_2}z|^2)\,\df x_2 < +\iy$), so $\lim_{x_2\to 0^+} x_2 z^2(x_2,t)$ exists; combined with $z(\cdot,t) \in L^2(\La)$, this forces
\begin{equation*}
	\lim_{x_2\to 0^+} x_2 z^2(x_2,t) = 0, \text{ for a.e. } t\in (0,T).
\end{equation*}

{\rm (4)} Note that from {\rm (3)} and $1 < 2-\eta < 2$ in $\La$, we have
\begin{equation*}
	s\iint_{\La_T} z^2|\xi_{tt}|\,\df x_2\df t
	\leq 2s\iint_{\La_T} z^2|\Theta''|\,\df x_2\df t
	\leq 40sT^2\iint_{\La_T} z^2\Theta^{\f{3}{2}}\,\df x_2\df t.
\end{equation*}
Using the lower bound $\Theta(t) \geq 256 T^{-8}$ (so that $1 \leq \f{T^4}{16}\Theta^{\f{1}{2}}$ and $1 \leq \f{T^8}{256}\Theta$), we estimate the right-hand side as follows:
\begin{itemize}
	\item For $\al\in (1,2)$, applying Young's inequality $ab \leq \f{1}{2}a^2 + \f{1}{2}b^2$ together with Lemma \ref{11.14.L2}\,{\rm (i)}, we obtain
	\begin{equation*}
		\begin{split}
			40sT^2\iint_{\La_T} z^2\Theta^{\f{3}{2}}\,\df x_2\df t
			&\leq Cs^2 \iint_{\La_T} \Theta^2 z^2x_2^{2-\al}\,\df x_2\df t + \f{(\al-1)^2}{4}T^4\iint_{\La_T}\Theta z^2 x_2^{\al-2}\,\df x_2\df t \\
			&\leq Cs^2 T^{8}\iint_{\La_T}\Theta^3z^2x_2^{2-\al}\,\df x_2\df t + T^4\iint_{\La_T} \Theta x_2^\al |\pt_{x_2}z|^2\,\df x_2\df t.
		\end{split}
	\end{equation*}
	\item For $\al = 1$, applying Young's inequality $ab \leq \f{1}{3}a^3 + \f{2}{3}b^{\f{3}{2}}$ together with Lemma \ref{11.14.L2}\,{\rm (ii)} (with $\beta = \f{1}{2}$), we obtain
	\begin{equation*}
		\begin{split}
			40sT^2\iint_{\La_T} z^2\Theta^{\f{3}{2}}\,\df x_2\df t
			&\leq Cs^2T^{\f{8}{3}} \iint_{\La_T} \Theta^{\f{5}{2}} z^2 x_2\,\df x_2\df t + \f{s^{\f{1}{2}}T^{\f{5}{3}}}{C(\f{1}{2})}\iint_{\La_T} \Theta z^2 x_2^{-\f{1}{2}}\,\df x_2\df t \\
			&\leq Cs^2 T^{\f{20}{3}}\iint_{\La_T}\Theta^3 z^2 x_2\,\df x_2\df t + s^{\f{1}{2}}T^{\f{5}{3}}\iint_{\La_T} \Theta x_2 |\pt_{x_2}z|^2\,\df x_2\df t.
		\end{split}
	\end{equation*}
\end{itemize}
Hence, for all $\al \in [1,2)$, we have
\begin{equation*}
	\begin{split} 
	&\f{s}{2}\iint_{\La_T} z^2|\xi_{tt}|\,\df x_2\df t\\
	&\leq Cs^2 (T^8 + T^{\f{20}{3}})\iint_{\La_T}\Theta^3 z^2 x_2^{2-\al}\,\df x_2\df t + (T^4 + s^{\f{1}{2}}T^{\f{5}{3}})\iint_{\La_T} \Theta x_2^\al |\pt_{x_2}z|^2\,\df x_2\df t.
	\end{split} 
\end{equation*}
Taking $s=\la(1+T^{\f{7}{2}}+T^{\f{20}{3}}+T^8)$, there exists $\la_0 \geq 1$, depending only on $\al$, such that for all $\la \geq \la_0$, the right-hand side is absorbed by the leading terms of the Carleman estimate.

Note that from {\rm (3)} we obtain 
\begin{equation*}
	\begin{split}
		\left|2s^2\iint_{\La_T} z^2x_2^\al (\pt_{x_2}\xi)(\pt_{x_2}\xi_t)\,\df x_2\df t\right|
		&\leq Cs^2\iint_{\La_T}\Theta|\Theta'|z^2x_2^{2-\al}\,\df x_2\df t\\
		&\leq Cs^2T^7\iint_{\La_T}\Theta^3z^2x_2^{2-\al}\,\df x_2\df t. 
	\end{split}
\end{equation*}

{\rm (5)} From {\rm (1)} and {\rm (3)}, the boundary term in $(P_1z,P_2z+Kz)_{L^2(\La_T)}$ is 
\begin{equation*}
	-(2-\al)s\int_0^T\Theta|\pt_{x_2}z|^2(1,t)\,\df t. 
\end{equation*}
Moreover, we have
\begin{equation*}
	-s\iint_{\La_T} zx_2^\al (\pt_{x_2}z)\pt_{x_2x_2} (x_2^\al \pt_{x_2}\xi)\,\df x_2\df t=0, 
\end{equation*}
\begin{equation*}
	\begin{split}
		&\al s\iint_{\La_T} x_2^{2\al-1}(\pt_{x_2}z)^2\pt_{x_2}\xi\,\df x_2\df t-2s\iint_{\La_T}x_2^\al (\pt_{x_2}z)^2\pt_{x_2}(x_2^\al \pt_{x_2}\xi)\,\df x_2\df t\\
		&=(2-\al)^2s\iint_{\La_T} \Theta x_2^\al (\pt_{x_2}z)^2\,\df x_2\df t, 
	\end{split}
\end{equation*}
and
\begin{equation*}
	-s^3\iint_{\La_T} z^2x_2^\al (\pt_{x_2}\xi)\pt_{x_2}\left[x_2^\al (\pt_{x_2}\xi)^2\right]\df x_2\df t=(2-\al)^4 s^3\iint_{\La_T} \Theta^3 z^2x_2^{2-\al}\,\df x_2\df t. 
\end{equation*}

{\rm (6)} From {\rm (4)} and {\rm (5)}, we deduce that there exist positive constants $C$ and $\la_0\geq 1$, depending only on $\al$, such that for all $\la\geq \la_0$ and $s=\la(1+T^{\f{7}{2}}+T^{\f{20}{3}}+T^8)$, we have 
\begin{equation*}
	\begin{split}
		&(P_1z,P_2z+Kz)_{L^2(\La_T)}\\
		&\geq -(2-\al)s\int_0^T\Theta |\pt_{x_2}z|^2(1,t)\,\df t\\
		&\hspace{4.5mm}+Cs\iint_{\La_T}\Theta x_2^\al |\pt_{x_2}z|^2\,\df x_2\df t+Cs^3\iint_{\La_T}\Theta^3z^2x_2^{2-\al}\,\df x_2\df t.
	\end{split}
\end{equation*}
Hence, for all $\la\geq \la_0$,
\begin{equation*}
	\begin{split} 
		&s\iint_{\La_T}\Theta x_2^\al |\pt_{x_2}z|^2\,\df x_2\df t+s^3\iint_{\La_T}\Theta^3z^2x_2^{2-\al}\,\df x_2\df t\\
		&\leq Cs\int_0^T\Theta |\pt_{x_2}z|^2(1,t)\,\df t+C\|e^{-s\xi}f_m\|_{L^2(\La_T)}^2, 
	\end{split} 
\end{equation*}
where the positive constant $C$ depends only on $\al$, and $s=\la(1+T^{\f{7}{2}}+T^{\f{20}{3}}+T^8)$.

{\rm (7)} Since 
\begin{equation*}
	\begin{split}
		\pt_{x_2}\vp_m
		&=\pt_{x_2} (ze^{s\xi})=e^{s\xi}\left(\pt_{x_2}z+sz\pt_{x_2}\xi\right)=e^{s\xi}\left(\pt_{x_2}z-(2-\al)s\Theta zx_2^{1-\al}\right), 
	\end{split}
\end{equation*}
and
\begin{equation*}
	\pt_{x_2}z=\pt_{x_2}\left(\vp_m e^{-s\xi}\right)=e^{-s\xi}\pt_{x_2}\vp_m+(2-\al)s\Theta \vp_m x_2^{1-\al}e^{-s\xi}=e^{-s\xi}\pt_{x_2}\vp_m  \text{ at } x_2=1, 
\end{equation*}
we obtain for all $m\in\N^*$, 
\begin{equation*}
	\begin{split}
		&s\iint_{\La_T} \Theta x_2^\al |\pt_{x_2}\vp_m|^2e^{-2s\xi}\,\df x_2\df t+s^3\iint_{\La_T}\Theta^3\vp_m^2x_2^{2-\al}e^{-2s\xi}\,\df x_2\df t\\
		&\leq Cs\int_0^T\Theta |\pt_{x_2}\vp_m|^2e^{-2s\xi}(1,t)\,\df t+C\|e^{-s\xi}f_m\|_{L^2(\La_T)}^2, 
	\end{split}
\end{equation*}
where the positive constant $C$ depends only on $\al$.

{\rm (8)} Finally, integrating by parts with respect to $x_2$ (using $z(1,t)=0$) and noting that $x_2 = x_2^{\f{\al}{2}} x_2^{\f{2-\al}{2}}$, we obtain
\begin{equation*}
	\begin{split}
		s^2\iint_{\La_T} \Theta^2 \vp_m^2e^{-2s\xi}\,\df x_2\df t
		&= s^2\iint_{\La_T} \Theta^2 z^2\,\df x_2\df t = -2s^2\iint_{\La_T} \Theta^2 x_2 z (\pt_{x_2}z)\,\df x_2\df t \\
		&\leq s\iint_{\La_T}\Theta x_2^\al |\pt_{x_2}z|^2\,\df x_2\df t+s^3\iint_{\La_T}\Theta^3z^2x_2^{2-\al}\,\df x_2\df t.
	\end{split}
\end{equation*}
Combining this with {\rm (7)}, we conclude that for all $\la \geq \la_0$,
\begin{equation*}
	\begin{split}
		&s\iint_{\La_T} \Theta x_2^\al |\pt_{x_2}\vp_m|^2e^{-2s\xi}\,\df x_2\df t
		+ s^2\iint_{\La_T} \Theta^2 \vp_m^2e^{-2s\xi}\,\df x_2\df t
		+ s^3\iint_{\La_T}\Theta^3\vp_m^2x_2^{2-\al}e^{-2s\xi}\,\df x_2\df t\\
		&\leq Cs\int_0^T\Theta |\pt_{x_2}\vp_m|^2e^{-2s\xi}(1,t)\,\df t+C\|e^{-s\xi}f_m\|_{L^2(\La_T)}^2,
	\end{split}
\end{equation*}
where the positive constant $C$ depends only on $\al$, and $s=\la(1+T^{\f{7}{2}}+T^{\f{20}{3}}+T^8)$.

{\rm (9)} Let $f=0$. Then $f_m=0$ for all $m\in\N^*$. Multiplying \eqref{11.14.12} by $\vp_m$ and integrating over $\La_T$, we obtain  
\begin{equation*}
	\f{1}{2}\int_\La \vp_m^2(x_2,T)\,\df x_2+\iint_{\La_T} x_2^\al |\pt_{x_2}\vp_m|^2\,\df x_2\df t+\la_m^{(1)}\iint_{\La_T} \vp_m^2\,\df x_2\df t=\f{1}{2}\int_\La \vp_m^2(x_2,0)\,\df x_2, 
\end{equation*}
and hence, since $\la_m^{(1)} \geq 0$,
\begin{equation*}
	\|\vp_m(t_2)\|_{L^2(\La)}\leq \|\vp_m(t_1)\|_{L^2(\La)} \quad \text{for all } 0 \leq t_1 \leq t_2 \leq T. 
\end{equation*}
In particular, $\|\vp_m(T)\|_{L^2(\La)}\leq \|\vp_m^0\|_{L^2(\Om)}$ for all $T>0$, and $\|\vp_m(T)\|_{L^2(\La)}^2 \leq \|\vp_m(t)\|_{L^2(\La)}^2$ for all $t \in [\f{T}{4}, \f{3T}{4}]$. Note that for $t \in [\f{T}{4}, \f{3T}{4}]$ and $x_2 \in (0,1)$, we have $\f{256}{T^8} \leq \Theta(t) \leq \f{65536}{81 T^8}$ and $0 < \xi(x_2,t) = \Theta(t)(2-x_2^{2-\al}) < 2\Theta(t) \leq \f{131072}{81 T^8}$. Integrating over $[\f{T}{4}, \f{3T}{4}]$ and using {\rm (8)} together with $\xi(1,t)=\Theta(t)$, we deduce that
\begin{equation}\label{11.14.16}
	\begin{split}
		s^2\int_\La \vp_m^2(x_2,T)\,\df x_2
		&\leq \f{2}{T} s^2 \int_{\f{T}{4}}^{\f{3T}{4}} \int_\La \vp_m^2(x_2,t)\,\df x_2\df t \\
		&\leq C T^{15} \exp\!\left(\f{262144}{81} s T^{-8}\right) s^2 \iint_{\La_T} \Theta^2 \vp_m^2 e^{-2s\xi}\,\df x_2\df t \\
		&\leq C s T^{15} \exp\!\left(\f{262144}{81} s T^{-8}\right) \int_0^T \Theta |\pt_{x_2}\vp_m|^2 e^{-2s\Theta}(1,t)\,\df t \\
		&\leq C T^{15} \exp\!\left(\f{262144}{81} s T^{-8}\right) \int_0^T |\pt_{x_2}\vp_m|^2(1,t)\,\df t,
	\end{split}
\end{equation}
where we used $\sup_{t\in(0,T)} \big(s\Theta(t)e^{-2s\Theta(t)}\big) \leq \f{1}{2e}$, and the positive constant $C$ depends only on $\al$.

\subsection{Observability}\label{S4.2}

{\rm (10)} Taking $s_0=\la_0(1+T^{\f{7}{2}}+T^{\f{20}{3}}+T^8)$ for some $\la_0\geq 1$ depending only on $\al$, and noting that $\f{T^{15}}{s_0^2} \leq \f{T^{15}}{\la_0^2(1+T^8)^2} \leq C e^{Cs_0T^{-8}}$ for all $T>0$, we obtain from \eqref{11.14.16} that
\begin{equation*}
	\|\vp_m(\cdot,T)\|_{L^2(\La)}^2\leq C e^{Cs_0T^{-8}}\|\pt_{x_2}\vp_m(1,\cdot)\|_{L^2(0,T)}^2, 
\end{equation*}
where the positive constant $C$ depends only on $\al$.

{\rm (11)} Finally, from \eqref{11.14.17}, the Parseval identity
\begin{equation*}
	\|\pt_{x_2}\vp(\cdot,1,\cdot)\|_{L^2(\La\ts (0,T))}^2=\sum_{m\in \N^*}\|\pt_{x_2}\vp_m (1,\cdot)\|_{L^2(0,T)}^2, 
\end{equation*} 
and the fact that $s_0$ does not depend on $m\in\N^*$, we obtain 
\begin{equation*}
	\|\vp(\cdot,T)\|_{L^2(\Om)}^2
	=\sum_{m\in\N^*} \|\vp_m(\cdot,T)\|_{L^2(\La)}^2\leq Ce^{Cs_0T^{-8}}\|\pt_{x_2}\vp(\cdot,1,\cdot)\|_{L^2(\La\ts (0,T))}^2, 
\end{equation*}
where the positive constant $C$ depends only on $\al$. In summary, we have established the following theorem.

\begin{theorem}\label{11.14.T1}
	Let $\vp$ be the weak solution of \eqref{01.27.1}. Then the following observability inequality holds:
	\begin{equation*}
		\|\vp(\cdot,T)\|_{L^2(\Om)}\leq C\|\pt_{x_2}\vp(\cdot,1,\cdot)\|_{L^2(\La\ts (0,T))}, 
	\end{equation*}
	where the positive constant $C$ depends only on $\al$ and $T$. 
\end{theorem}

\begin{remark}
	Note that $\La \ts \{1\} = \Ga_2^1$ corresponds to the top non-degenerate boundary portion of $\Om$. Moreover, the explicit form of the observability constant derived in {\rm (10)}-{\rm (11)} yields $C = C_1 \exp\!\big(C_2(1 + T^{-8})\big)$ for some constants $C_1, C_2 > 0$ depending only on $\al$, which captures the classical short-time blow-up rate as $T \ra 0^+$ while remaining bounded as $T \ra +\iy$. Finally, by J.-L. Lions' Hilbert Uniqueness Method \cite{Lions}, Theorem \ref{11.14.T1} directly implies the boundary null controllability of the corresponding forward/backward degenerate parabolic system with control acting on $\Ga_2^1 \ts (0,T)$.
\end{remark}


\begin{thebibliography}{}
	 \bibitem{Alabau}
	 F. Alabau-Boussouira, P. Cannarsa and G. Fragnelli, Carleman estimates for degenerate parabolic operators with applications to null controllability, {\it J. Evol. Equ.}, 6(2006), 161-204.
	 
	 \bibitem{Araruna}
	 F.D. Araruna, B.S.V. Araújo, E. Fernández-Cara, Carleman estimates for some two-dimensional degenerate parabolic PDEs and applications, {\it SIAM J. Control Optim.}, 57(2019), 3985–4010.
	 
	 \bibitem{Barcena}
	 J.A., B\'arcena-Petisco, M. Cavalcante,  G.M.  Coclite, N. De Nitti,   and  E. Zuazua,  Control of hyperbolic and parabolic equations on networks and singular limits, {\it Math. Control Relat. Fields}, 15 (2025), 348-389. 
	 
	 \bibitem{Beauchard}
	 K. Beauchard, P. Cannarsa, R. Guglielmi, Null controllability of Grushin-type operators in dimension two, {\it J. Eur. Math. Soc.}, 16(2014), 67–101.
	 
	 
	 \bibitem{Brezis}
	 H. Brezis, {\it Functional Analysis, Sobolev Spaces and Partial Differential Equations}, Springer, New York, 2011. 
	 
	 \bibitem{Buffe}
	 R. Buffe, K.D. Phung and A. Slimani, An optimal spectral inequality for degenerate operators, {\it SIAM J. Control Optim.}, 62(2024), 2506-2528. 
	 
	 \bibitem{Cannarsa1}
	 P. Cannarsa, P. Martinez and J. Vancostenoble, The cost of controlling weakly degenerate parabolic equations by boundary control, {\it Math. Control Relat. Fields}, 7(2017), 171-211. 
	 
	 \bibitem{Cannarsa}
	 P. Cannarsa, P. Martinez, J. Vancostenoble, Global Carleman estimates for degenerate parabolic operators with applications, {\it Mem. Amer. Math. Soc.}, 239(1133), 2016.
	 
	 
	 \bibitem{Coron}
	 J.M. Coron, {\it Control and Nonlinearity}, American Mathematical Society, Rhode Island, 2007.
	 
	 
	 
	 
	 \bibitem{Dautray}
	 R. Dautray and J.-L. Lions, {\it Mathematical analysis and numerical methods for science and technology}, Vol. 3, Springer-Verlag, Berlin, 1990.
	 
	 \bibitem{Evans}
	 L.C. Evans, {\it Partial Differential Equations}, American Mathematical Society, New York, 2010. 
	 
	 \bibitem{Fursikov}
	 A.V. Fursikov, O.Yu. Imanuvilov, {\it Controllability of Evolution Equations}, Lecture Note Series, vol. 34, Research Institute of Mathematics, Seoul National University, Seoul, 1996.
	 
	 
	 \bibitem{GC}
	 J. Garcia-Cuerva and J.R. de Francia, {\it Weighted Norm Inequalities and Related Topics}, North-Holland Publishing Co., Amsterdam, 1985.
	 
	 
	 
	 \bibitem{Guo}
	 B.-Z. Guo, D.-H. Yang and J. Zhong, A Shape Design Approximation for Degenerate
	 Partial Differential Equations with Degenerate Part Boundary and Application, {\it J. Optim. Theory Appl.}, 209(2026),  https://doi.org/10.1007/s10957-026-03011-4.
	 
	 
	 \bibitem{Heinonen}
	 J. Heinonen and T. Kilpenl\"ainen and O. Martio, {\it Nonlinear Potential Theory of Degenerate Elliptic Equations}, Oxford University Press, New York, 1993.
	 
	 \bibitem{Komornik}
	 V. Komornik, {\it Exact Controllability and Stabilization. The Multiplier Method}, Wiley-Masson, Paris, 1994.
	 
	 \bibitem{Lions}
	 J.L. Lions, Exact controllability, stabilizability and perturbations for distributed systems, {\it SIAM Rev.}, 30(1988), 1-68.
	 
	 \bibitem{Lu}
	 Q. L\"u and X. Zhang, {\it Exact Controllability for a Refined Stochastic Wave Equation}, In: Mathematical Control Theory for Stochastic Partial Differential Equations. Probability Theory and Stochastic Modelling, vol 101. Springer, Cham.
	 
	 
	 \bibitem{Miller}
	 L. Miller, A direct Lebeau-Robbiano strategy for the observability of heat-like semigroups, Discrete Contin. Dyn. Syst. Ser. B 14 (2010) 1465–1485.
	 
	 \bibitem{Privat}
	 Y. Privat, E. Tr\'elat, and E. Zuazua, Optimal observability of the multi-dimensional wave and Schr\"odinger equations in quantum ergodic domains, {\it J. Eur. Math. Soc.}, 18(2016), 1043-1111.
	 
	 \bibitem{Rousseau}
	 J. Le Rousseau, G. Lebeau, L. Robbiano, {\it Elliptic Carleman Estimates and Appli-cations to Stabilization and Controllability: Vol I. Dirichlet Boundary Conditions on Euclidean Space}, Birkhäuser, Cham, 2021.
	 
	 \bibitem{Skrepek}
	 N. Skrepek, Well-posedness of linear first order port-Hamiltonian systems on multidimensional spatial domains, {\it Evol. Equ. Control Theory}, 10(2021), 965–1006.
	 
	 \bibitem{Weiss}
	 M. Tucsnak and G. Weiss, {\it Observation and Control for Operator Semigroups}, Birkh\"auser, Basel, 2009.
	 
	 \bibitem{Yang}
	 D.-H. Yang, B.-Z. Guo, Null controllability of a class of degenerate parabolic equations subject to Dirichlet boundary conditions, {\it Syst. Control Lett.}, 209(2026), 106361.
	 
	 \bibitem{Yang7}
	 D.H. Yang and B.-Z. Guo, Approximation of Degenerate Hyperbolic Equations
	 with Interior Degeneracy and Applications to
	 Controllability,  https://arxiv.org/pdf/2605.09069.
	 
	 \bibitem{Yang8}
	 D.H. Yang and B.-Z. Guo, Shape design for a class of high-dimensional parabolic equations withboundary degeneracy and applications to boundary observability, {\it Syst. Control Lett.},  219(2027), 106635.
	 
	 \bibitem{Yang4}
	 D.H. Yang, W. Wu, B.Z. Guo, and S. Chai, On exact controllability for a class of 2-D
	 Grushin hyperbolic equations, {\it J. Differ. Equ.}, 448(2025), 113710.
	 
	 \bibitem{Yang9}
	 D.-H. Yang, M. Gu, B.-Z. Guo, G. Shokor, Null controllability for degenerate parabolic equations with internal control applied on a measurable subset, {\it J. Math. Anal. Appl.}, 566(2027), 131072.
	 
	 \bibitem{Yang5}
	 D. Yang and J. Zhong, Observability inequality of backward stochastic heat equations
	 for measurable sets and its applications, {\it SIAM J. Control Optim.}, 54(2016), 1157–1175.
	 
	 \bibitem{Yang1}
	 D.H. Yang  and J. Zhong, Non-homogeneous boundary value problems for second-order degenerate hyperbolic equations and their applications, https://arxiv.org/abs/2602.07271.
	 
	 \bibitem{Yang2}
	 D.H. Yang and J. Zhong, Hidden Boundary Trace Regularity and an
	 Observability Estimate with Interior Remainder for
	 Boundary-Degenerate Hyperbolic Equations,   https://arxiv.org/pdf/2605.01254. 
	 
	 \bibitem{Yang3}
	 D.H. Yang and J. Zhong, Shape-Design Approximation for a Class of Degenerate
	 Hyperbolic Equations with a Degenerate Boundary
	 Point and Its Application to Observability,  https://arxiv.org/pdf/2603.10428. 
	 
	 \bibitem{Yang6}
	 D.H. Yang and Y. Zhou, Shape design for degenerate hyperbolic equation with
	 degenerate boundary and its application to
	 observability, https://arxiv.org/pdf/2608.12754. 
	 
	 \bibitem{Zuazua}
	 E. Zuazua, Exact {\it Controllability and Stabilization of the Wave Equation}, Springer, Cham, 2024.
\end{thebibliography}
\end{document}